\documentclass[10pt]{article}
\usepackage{latexsym, amsmath, amssymb, amsthm}
\usepackage{enumerate, mathrsfs, bbm}
\usepackage{graphicx, tikz}
\usepackage{authblk, setspace, cite}

\usepackage[top=1 in, bottom=1 in, left=1.1 in, right=1.1 in]{geometry}
\usepackage[pdftex,linkcolor=red,citecolor=blue,backref=page]{hyperref}
\numberwithin{equation}{section}

\newcommand{\keywords}[1]{\par\noindent\textbf{Keywords:} #1}
\newtheorem{thm}{Theorem}[section]
\newtheorem{lem}[thm]{Lemma}
\newtheorem{defi}[thm]{Definition}

\newtheorem{pro}[thm]{Proposition}
\newtheorem{rem}[thm]{Remark}

\def\be{\begin{equation}}     \def\ee{\end{equation}}
\def\les{\lesssim}
\def\doteq{:=}

\title{A sharp trilinear estimate with applications to a sixth-order Boussinesq equation}
\author{Yuhao Xie\\
	School of Mathematical Sciences,\\
	University of Electronic Science and Technology of China,\\
	Chengdu, Sichuan 610054, China \\
	\texttt{xieyuhao@std.uestc.edu.cn}	\and
	Shenghao Li\footnote{Corresponding author} \\
	School of Mathematical Sciences,\\
	University of Electronic Science and Technology of China,\\
	Chengdu, Sichuan 610054, China \\
	\texttt{lish@uestc.edu.cn}}
\date{}

\begin{document}
	\maketitle
	\begin{abstract}
	In this paper,	we consider the  sixth-order Boussinesq equation with a cubic nonlinearity, 
	\begin{equation*}
	u_{tt}-u_{xx}+k u_{xxxx}-u_{xxxxxx}=\left(  u^3 \right)_{xx},
	\end{equation*}which was introduced by Zhong and Li\cite{zhong2025local} from the Euler equation under the shallow-water assumption. We first derive the key trilinear estimate for $s>-\frac{2}{3}$, through pure Strichartz estimates technique (see \cite{kenig1993cauchy,huo2007refined}). Then, we improve it to $s>-\frac{3}{4}$ by combining Strichartz estimates technique and the $\left[ k;Z \right]$-multiplier norm method \cite{tao2006nonlinear}. Local well-posedness is then established in the associated Bourgain-type spaces, $X^{s,b}$, for $s>-\frac34$, which improves the previous results of Zhong-Li\cite{zhong2025local}($s>\frac12$) and Esfahani-Tesfahun\cite{esfahani2025well}($s>-\frac16$). In addition, a counterexample shows the failure of the key trilinear estimate for any $s<-\frac34$.
	\end{abstract}
\noindent \keywords{Sixth-order Boussinesq equation, Bougain spaces, local well-posedness, trilinear estimate,\\ Strichartz estimates, $\left[ k;Z \right]$-multiplier norm method.}
	\section{Introduction}\label{section 1}
	\hspace{1em}
The original sixth order Boussinesq equation (SOBE),
	\be\label{1.1}
	u_{tt}-u_{xx}-u_{xxxx}-u_{xxxxxx}+\left( u^2 \right) _{xx}=0,
	\ee
	was first derived from the Euler equation under shallow waves assumption with a higer order correct by Christov, Maugin, and Velarde \cite{christov1996well} to remedy the ill-posedness of the well-known Boussinesq equation \cite{boussinesq1872theorie}:
	\be\label{1.2}
	u_{tt}-u_{xx}-u_{xxxx}+\left( u^2 \right) _{xx}=0.
	\ee
	The SOBE had been applied in ocean engineering, nonlinear optics, and nonlinear lattice dynamics in elastic crystals. However, in the derivation of the SOBE, certain nonlinear terms were neglected for the sake of simplicity. Based on this motivation, Zhong and Li\cite{zhong2025local} derived the fully generalized SOBE(gSOBE),
	\be\label{1.3}
	u_{tt}-u_{xx}-u_{xxxx}-u_{xxxxxx}-\left( u^2 \right) _{xx}-\left( u^2 \right) _{xxxx}-\left( uu_{xx} \right) _{xx}-\left( u^3 \right) _{xx}=0,
	\ee
	from  $abcd$ systems introduced by Bona, Chen, Saut \cite{bona2002boussinesq,bona2004boussinesq}. Thus, both the quadratic and cubic nonlinearities are physically meaningful and pose delicate mathematical challenges. Let us first briefly review the well-posedness results for the SOBE.\par
	The studies for initial value problems(IVP) of SOBE:
	\be\label{1.4}
	\left\{ \begin{array}{l}
		u_{tt}-u_{xx}+ku_{xxxx}-u_{xxxxxx}=\left( f\left( u \right) \right) _{xx},\quad x, t\in \mathbb{R},\\
		u\left( x,0 \right) =\varphi \left( x \right) \in H^s\left( \mathbb{R} \right) ,\quad u_t\left( x,0 \right) =\psi ^{\prime\prime}\left( x \right) \in H^{s-1}\left( \mathbb{R} \right) ,\\
	\end{array} \right. 
	\ee
	are well-developed in the past decades due to the comprehensive theories on IVPs of dispersive equations including the KdV equation and the ``good'' Boussinesq equation. When the nonlinear term is of quadratic nonlinearity, $f\left( u \right) =u^2$, Esfahani and Farah \cite{esfahani2012local} showed that \eqref{1.4} is locally well-posed for $s>-\frac{1}{2}$ by using the suitable Bourgain-type space, $X^{s,b}$ with $b>\frac{1}{2}$. Later, Esfahani and Wang \cite{esfahani2014bilinear} improved their result to $s>-\frac{3}{4}$ applying the $\left[ k;Z \right]$-multiplier norm method introduced by Tao \cite{tao2001multilinear}. The related initial-boundary value problem(IBVP) was also studied by Li, Chen, Yang and Zhang \cite{li2019wellposedness,li2020low,li2022lower} with related spaces accordingly. When \eqref{1.4} is concerned with the power-law-type nonlinearity, $f\left( u \right) =\left| u \right|^pu$ ($p>0$), Esfahani, Farah, and Wang \cite{esfahani2012global} proved that \eqref{1.4} is locally well-posed for,
	$$\left\{ \begin{array}{l}
	s\ge 0,\quad 0<p <4,\\
	s\ge 1,\quad p \ge 4,\\
	\end{array} \right.$$ which is mainly relying on the estimates of oscillatory integrals introduced by Kenig \cite{kenig1991oscillatory}. In addition, Esfahani, and Wang showed global well-posedness for $p=2$ and $\frac23<s<2$. Geba, and Witz improved this result for $p=2l$ and $2-\frac{2}{3l}<s<2$, where $l\in\mathbb{N}^{+}$. Moreover, the high-dimensional case of \eqref{1.4}:
	\be\label{1.5}
	\left\{ \begin{array}{l}
		u_{tt}=\varDelta \left( u-k\varDelta u+\varDelta ^2u+f\left( u \right) \right) ,\ x\in \mathbb{R}^n,\ t\ge 0,\\
		u\left( x,0 \right) =\varphi \left( x \right) ,\ u_t\left( x,0 \right) =\psi \left( x \right) ,\\
	\end{array} \right.
	\ee was studied by Esfahani and Tesfahun \cite{esfahani2025well} with cubic nonlinearity, $f\left( u \right) =\pm u^3$. They established the well-posedness of \eqref{1.5} in $H^s\left( \mathbb{R}^n \right) \times H^{s-3}\left( \mathbb{R}^n \right)$ for,
	$$\left\{ \begin{array}{l}
	s>-\frac{1}{6},\quad \ \ n=1,\\
	s>\frac{2n-3}{6},\quad 2\le n\le 4,\\
	s>\frac{2n-5}{4},\quad n\ge 5,\\
	\end{array} \right.$$ 
	based on trilinear estimates in $X^{s,b}$ with appropriate localized Strichartz estimate. On the other hand, Zhong and Li \cite{zhong2025local} studied the IVP of gSOBE:
	\be\label{1.6}
	\left\{ \begin{array}{l}
		u_{tt}-u_{xx}+ku_{xxxx}-u_{xxxxxx}=\left( u^2 \right) _{xx}+\left( u^2 \right) _{xxxx}+\left( uu_{xx} \right) _{xx}+\left( u^3 \right) _{xx},\quad \ x\in \mathbb{R},t\ge 0,\\
		u\left( x,0 \right) =\varphi \left( x \right) \in H^s\left( \mathbb{R} \right) ,\quad u_t\left( x,0 \right) =\psi ^{\prime\prime}\left( x \right) \in H^{s-1}\left( \mathbb{R} \right) ,\\
	\end{array} \right.
	\ee
	and showed that \eqref{1.6} is locally well-posed for $s>\frac{1}{2}$ under $X^{s,b}$ framework. Thus, the best known well-posedness result for the cubic SOBE (cSOBE) holds for $s>-\frac16$.\par 
	In this paper, we continue to work on the gSOBE and intend to improve the result in \cite{zhong2025local,esfahani2025well}. The theories for dispersive equations with quadratic nonlinearity is well developed(see \cite{esfahani2012local,esfahani2014bilinear,li2020low,li2022lower,cavalcante2017initial,holmer2006initial,kenig1993cauchy,kenig1996bilinear,kishimoto2013sharp,li2023lower,li2022non,yang2024effect}), therefore, we will focus on equation with cubic term $\left(u^3\right)_{xx}$. More precisely, we study the initial-value problem of cSOBE,
	\be\label{1.7}
	\left\{ \begin{array}{l}
		u_{tt}-u_{xx}+k u_{xxxx}-u_{xxxxxx}=\left(  u^3 \right)_{xx},\quad x, t\in \mathbb{R},\\
		u\left( x,0 \right) =\varphi \left( x \right) ,\ u_t\left( x,0 \right) =\psi ^{\prime\prime}\left( x \right) ,\\
	\end{array} \right.
	\ee
	where $k=\pm1$. 
	Before presenting the main theorem,
	we first introduce some corresponding spaces for the cubic SOBE.
	\begin{defi} For $s,b\in \mathbb{R}$, $X^{s,b}$ denotes the completion of the Schwartz class $S\left( \mathbb{R}^2 \right)$ with,
		$$\lVert u \rVert _{X^{s,b}}:=\lVert \left< \xi \right> ^s\left< \left| \tau \right|-\phi^{*} \left( \xi \right) \right> ^b\hat{u}\left( \xi ,\tau \right) \rVert _{L_{\xi ,\tau}^{2}\left( \mathbb{R}^2 \right)},$$
		where $\phi^{*} \left( \xi \right) =\sqrt{\xi ^6+k\xi ^4+\xi ^2}$, $\left< x \right> =1+\left| x \right|$ and $\hat{u}$ denotes the Fourier transform on both time and space of $u$. We denote $X_{T}^{s,b}:=X^{s,b}|_{\mathbb{R}\times \left( 0,T \right)}$ with the quotient norm:
		$$\lVert u \rVert _{X_{T}^{s,b}}:=\underset{w\in X^{s,b}}{inf}\left\{ \lVert w \rVert _{X^{s,b}}:w\left( x,t \right) =u\left( x,t \right) \ on\ \mathbb{R}\times \left( 0,T \right) \right\}.$$
	\end{defi}
We now present the main results as follows. 
\begin{thm}\label{thm 1.2}
	Let $s>-\frac{3}{4}$ be given, then for any $b\in\left( \frac{1}{2},\sigma_0 \right)$, we can find $T=T\left( s,b \right) >0$ such that if, $$\left( \varphi ,\psi \right) \in H^s\left( \mathbb{R} \right) \times H^{s-1}\left( \mathbb{R} \right),$$
	then the IVP \eqref{1.7} admits a unique solution $u\in X_{T}^{s,b}\subset C\left( \left[ -T,T \right] ;H^s(\mathbb{R})\right)$, and the corresponding solution map is real analytic.
\end{thm} 
To achieve this, we need to establish the key trilinear estimate.  In fact, for a general dispersive equation with phase function $h(\xi)$, to show local well-posedness for the IVP by the contraction mapping principle, one may need to prove a multilinear estimate of the following form:
\be\label{1.8}
\lVert G\left( u \right) \rVert _{X_{\tau =h\left( \xi \right)}^{s,\sigma -1}}\les\lVert u \rVert _{X_{\tau =h\left( \xi \right)}^{s,b}}^{k},
\ee
 where $G(u)$ denotes the nonlinear term of the dispersive equation, with $\sigma\ge b>\frac12$. Then, by duality, to prove \eqref{1.8}, it suffices to show,
\be\label{1.9}
\int_{A_{k+1}}{\left| \frac{\left< \xi _{k+1} \right> ^s\prod_{j=1}^{k+1}{m_j\left( \xi _j \right) f_j\left( \xi _j,\tau _j \right)}}{\left< L_{k+1} \right> ^{1-\sigma}\prod_{j=1}^k{\left< \xi _j \right> ^s\left< L_j \right> ^b}} \right|}\les\prod_{j=1}^{k+1}{\lVert f_j \rVert _{L_{\xi ,\tau}^{2}}},\quad f_j\in L^2(\mathbb{R}^2),
\ee
where $m_j$ are some monomials, $A_{k+1}$ denotes the ``hyperplane",
\begin{equation*}
A_{k+1}\left( \mathbb{R}^2 \right) :=\left\{ \left( \vec{\xi}, \vec{\tau} \right) :\sum_{j=1}^{k+1}{\xi _j}=\sum_{j=1}^{k+1}{\tau _j}=0 \right\} ,
\end{equation*}
and $L_j$ denotes the modulation $L_j\left( \xi _j,\tau _j \right) :=\tau _j-h\left( \xi _j \right)$, with $\vec{\xi }=\left( \xi _1,...,\xi _{k+1} \right)$, $\vec{\tau }=\left( \tau _1,...,\tau _{k+1} \right)$, $k\in\mathbb{N}$, $k\ge2$. One approach to establishing \eqref{1.9} is to use Hölder's inequality and Strichartz estimates. For,
$$ \widehat{F_{b_j}^{\left( j \right)}}\left( \xi _j,\tau _j \right) :=\frac{m^*_j\left( \xi _j \right) f_j}{\left< L_j \right> ^{b_j}},\ j=1,\ldots,k+1,$$ on different regions of $A_{k+1}$ in \eqref{1.9}, with different weights $m^*_j$ and exponents $b_j$, by Plancherel's equality and Hölder's inequality, \eqref{1.9} is equivalent to,
\be\label{1.10}
	LHS\ of\ \eqref{1.9}\les \prod_{j=1}^{k+1}{\lVert F_{b_j}^{\left( j \right)} \rVert _{L_{x}^{p_j}L_{t}^{q_j}}},
\ee
with Hölder's pairs satisfying $\sum_{j=1}^{k+1}{\frac{1}{p_j}}=\sum_{j=1}^{k+1}{\frac{1}{q_j}}=1$.
Thus, \eqref{1.9} can be obtained as long as we have some Strichartz estimates in the following form.
\be\label{1.11} 
\lVert F_{b_j}^{\left( j \right)} \rVert _{L_{x}^{p_j}L_{t}^{q_j}}\les\lVert f_j \rVert _{L_{\xi ,\tau}^{2}},\ j=1,\ldots,k+1.
\ee
Therefore, using the pure Strichartz estimates technique, i.e., the idea in \eqref{1.10} and \eqref{1.11}, we obtain the following result for the cSOBE case.
\begin{thm}(\textbf{By pure Strichartz estimates technique})\label{thm 1.3}
	For any $s>-\frac{2}{3}$, and each time localized function $u_j$($\underset{t}{supp}u_j\subset \left\{ t|\left| t \right|<2 \right\} $), $j=1,2,3$, there exists a $\sigma_0:=\min \left\{ \frac{7}{10},\frac{5}{4}+s \right\}>\frac12$ such that for any $\frac12<b<\sigma<\sigma_0$, one has,
	\be\label{1.12}
	\Big\lVert \left( \frac{\xi ^2\widehat{u_1u_2u_3}}{\phi^* \left( \xi \right)} \right) ^{\lor} \Big\rVert _{X^{s,\sigma-1}}\lesssim \prod_{j=1}^3{\lVert u_j \rVert _{X^{s,b}}}.
	\ee
\end{thm}
On the other hand, we obtain a negative result as well.
\begin{thm}\label{thm 1.4}
	For any $s<-\frac34$ and any $b,\sigma\in\mathbb{R}$, the trilinear estimate \eqref{1.8} fails.
\end{thm}
We notice that there is a gap in the index $s$ between Theorem \ref{thm 1.3}($s>-\frac23$) and Theorem \ref{thm 1.4}($s<-\frac34$). As shown in the works on the IVP for the fourth-order nonlinear Schrödinger equation
\cite{huo2005cauchy,huo2007refined}, the fifth-order shallow water equations
by Huo and Jia \cite{jia2009well}, and our work on the IBVP for the cubic nonlinear
Schrödinger equation with higher-order dispersion\cite{xie2026lower}, the pure Strichartz
estimate technique can yield the optimal index $s$, but it seems to encounter difficulties for cSOBE. To estimate the integral over $A_4$, we will need to decompose the region into the following subregions.
\begin{equation*}
\begin{aligned}
&\text{\textbf{A: Low-Low-Low interaction}}:
&& |\xi_1|, |\xi_2|, |\xi_3|\lesssim 1,\\
&\text{\textbf{B: High-Low-Low interaction}}:
&& |\xi_3|\gg 1,\quad |\xi_1|, |\xi_2|\lesssim 1,\\
&\text{\textbf{C: High-High-Low interaction}}:
&& |\xi_3|, |\xi_2|\gg 1,\quad |\xi_1|\lesssim 1,\\
&\text{\textbf{D: High-High-High$\times$High interaction}}:
&& |\xi_1|, |\xi_2|, |\xi_3|\gg 1,\quad
|\xi_4|\gtrsim \min_{j=1,2,3}\{|\xi_j|\},\\
&\text{\textbf{E: High-High-High$\times$Low interaction}}:
&& |\xi_1|, |\xi_2|, |\xi_3|\gg 1,\quad
|\xi_4|\ll \min_{j=1,2,3}\{|\xi_j|\}.
\end{aligned}
\end{equation*}
In cases $A,B,C,$ and $D$, we can establish the estimate that are valid for $s>-\frac34$.
However, in case $E$, we cannot have the desired estimate for any $s\le-\frac23$ by the pure Strichartz estimates technique. In order to improve the conclusion, we introduce another method.\par
Another approach is the $\left[ k;Z \right]$-multiplier norm method. The $\left[ k;Z \right]$-multiplier norm method, introduced by Tao\cite{tao2006nonlinear}, provides a systematic approach to multilinear estimates for dispersive equations. In the view of $\left[ k;Z \right]$-multiplier norm method, \eqref{1.9} is equivalent to,
\begin{equation*}
\lVert \mathcal{M} \rVert _{\left[ 4;\mathbb{R}^2 \right]}\les1,
\end{equation*}
where $\mathcal{M}:=\frac{\left< \xi _{k+1} \right> ^s\prod_{j=1}^{k+1}{m_j\left( \xi _j \right)}}{\left< L_{k+1} \right> ^{1-\sigma}\prod_{j=1}^k{\left< \xi _j \right> ^s\left< L_j \right> ^b}}$, for the definition of $\lVert \mathcal{M} \rVert _{\left[ 4;\mathbb{R}^2 \right]}$, see \eqref{3.27}. The key is to analyze the resonance function $H$, defined by,
$$H(\xi_1,\tau_1,\ldots,\xi_{k+1},\tau_{k+1})=\sum_{j=1}^{k+1}{L_j}.$$
By Cauchy-Schwarz inequality, $\lVert \mathcal{M} \rVert _{\left[ 4;\mathbb{R}^2 \right]}\les1$ is equivalent to,
\be\label{1.13}
\underset{\xi _{k+1},\tau _{k+1}}{sup}\frac{\left< \xi _{k+1} \right> ^sm_{k+1}\left( \xi _{k+1} \right)}{\left< L_{k+1} \right> ^{1-\sigma}}\left( \int_{A_{k+1}}{\frac{\prod_{j=1}^k{m_j^2\left( \xi _j \right)}}{\left< L_{k+1}-H \right> ^{2b}\prod_{j=1}^k{\left< \xi _j \right> ^{2s}}}} \right) ^{\frac{1}{2}}\les1.
\ee
Then, we analyze \eqref{1.13} on different regions of $A_{k+1}$, similar as before.
The idea in \eqref{1.13} works well for dispersive equations with quadratic nonlinearity (see \cite{kenig1996bilinear,kenig1996quadratic,esfahani2014bilinear,li2022lower,li2022non,li2023lower}). It can be applied for the cubic dispersive equations as well. For example, it was used by Erdogan and Tzirakis\cite{erdogan2016regularity} to study the IBVP of the cubic nonlinear Schrödinger equation(cNLS) on the half line.
 However, estimating \eqref{1.13} relies heavily on the structure of the resonance function $H$. For the SOBE, its $X^{s,b}$ norm is defined as,
 $$\lVert u \rVert _{X^{s,b}_{SOBE}}=\lVert \left< \xi \right> ^s\left< \left| \tau \right|-\left| \xi \right|\sqrt{\xi ^4+\xi ^2+1} \right> ^b\hat{u}\left( \xi ,\tau \right) \rVert _{L_{\xi ,\tau}^{2}}.$$
 For quadratic nonlinearity, one needs to analyze more than ten cases for sign of the elements in both $\vec{\xi }$ and $\vec{\tau }$ for the resonance function due to the specialty of the SOBE (for details, see \cite{esfahani2012local,esfahani2014bilinear,li2020low,li2022lower}). Furthermore, for the cubic nonlinearity, the number of cases grows rapidly, which seems impractical to carry out.\par
  To overcome this difficulty, we combine Strichartz estimates technique along with the $\left[ k;Z \right]$-multiplier norm method. One of the advantages of the $\left[ k;Z \right]$-multiplier norm method is that it can reduce multilinear estimates to lower-order estimates. More precisely, for $k_1,k_2\ge1$, we have the following lemma.
\begin{lem}(\textbf{Composition property})\cite{tao2001multilinear}\label{lem 1.5}
\be\label{1.14}
\begin{aligned}
&\lVert \mathcal{M}_1\left( \xi _1,\tau _1,\ldots,\xi _{k_1},\tau _{k_1} \right) \mathcal{M}_2\left( \xi _{k_1+1},\tau _{k_1+1},\ldots,\xi _{k_1+k_2},\tau _{k_1+k_2} \right)\rVert _{\left[ k_1+k_2;\mathbb{R}^2 \right]}\\
\le&\lVert \mathcal{M}_1\left( \xi _1,\tau _1,\ldots,\xi _{k_1},\tau _{k_1} \right) \rVert _{\left[ k_1+1;\mathbb{R}^2 \right]}\lVert \mathcal{M}_2\left( \xi _1,\tau _1,\ldots,\xi _{k_2},\tau _{k_2} \right) \rVert _{\left[ k_2+1;\mathbb{R}^2 \right]}.
\end{aligned}
\ee
\end{lem}
Our method can be described as follows. The unfavorable region is characterized by the frequency and the modulation interaction,
\begin{equation*}
\text{\textbf{E$^*$: High-High-High$\times$Low interaction}}:
|\xi_1|, |\xi_2|, |\xi_3|\gg1,\quad
|\xi_4|\ll \min_{j=1,2,3}\{|\xi_j|\},\quad |L_4|=\mathrm{MAX},
\end{equation*}
with $MAX:=\underset{j=1,2,3,4}{\max}| L_j | $. In the region $A_4\setminus E^*$, we use pure Strichartz estimates technique to avoid complicated resonance analysis, which allows $s>-\frac34$. Then, in the region $E^*$, we decompose the multiplier $m$ as,
$$\mathcal{M}=\mathcal{M}_{\left( 1,4 \right)}\left( \xi _1,\tau _1,\xi _4,\tau _4 \right)\mathcal{M}_{\left( 2,3 \right)}\left( \xi _2,\tau _2,\xi _3,\tau _3 \right).$$
Furthermore, we prove
$\|\mathcal{M}_{(1,4)}\|_{[3;\mathbb{R}^2]}\les 1$ by Strichartz estimates, and derive
$\|\mathcal{M}_{(2,3)}\|_{[3;\mathbb{R}^2]}\les 1$ using the idea in \eqref{1.13}.
The latter one is in fact a restricted bilinear $L^2$ Strichartz estimate for the SOBE. Estimates of this type have already been used in the low-regularity theory for KdV\cite{grunrock2005bilinear} and the fourth-order cubic Schrödinger equation\cite{seong2021well} in various frequency regimes. Consequently, we obtain a sharp trilinear estimate as follows.
	\begin{thm}\label{thm 1.6}
	For any $s>-\frac{3}{4}$, and each time localized function $u_j$($\underset{t}{supp}u_j\subset \left\{ t|\left| t \right|<2 \right\} $), $j=1,2,3$, there exists a $\sigma_0:=\min \left\{ \frac{7}{10},\frac{5}{4}+s \right\}>\frac12$ such that for any $\frac12<b<\sigma<\sigma_0$, one has,
	\begin{equation*}
	\Big\lVert \left( \frac{\xi ^2\widehat{u_1u_2u_3}}{\phi^* \left( \xi \right)} \right) ^{\lor} \Big\rVert _{X^{s,\sigma-1}}\lesssim \prod_{j=1}^3{\lVert u_j \rVert _{X^{s,b}}}.
	\end{equation*}
\end{thm} 
With the above trilinear estimate, through a standard contraction mapping principle technique, the local well-posedness Theorem \ref{thm 1.2} can be obtained based on the studies of linearized problem of SOBE in \cite{esfahani2012local,esfahani2014bilinear}. For details, interested readers can refer to Section \ref{section 5}. One shall notice that we do improve such result when comparing to $s>\frac{1}{2}$ in \cite{zhong2025local} and $s>-\frac{1}{6}$ in \cite{esfahani2025well}. 
\begin{rem}\label{rem 1.7}
	Moreover, we point out that this method can be also applied for bilinear estimates. For bilinear estimates, one of the advantages of Strichartz estimates technique is that it needs less tedious discussion than $\left[ k;Z \right]$-multiplier norm method, especially for SOBE. Such application of this method may be shown in the future. However, it seems that Strichartz estimates technique can not directly indicate the optimal conclusion of index $s$. According to Kenig's early work on KdV equation, reader can observe that there still exists a gap between $-\frac{5}{8}$ \cite{kenig1993cauchy} and $-\frac{3}{4}$ \cite{kenig1996bilinear}. The similar situation also happens to bilinear estimate of SOBE. We conjecture that this gap can be bridged by a bilinear $L^2$ Strichartz estimates under different frequency settings, for details, see Remark \ref{rem 3.5}. In addition, the approach adopted here, which combines Strichartz estimates with the $\left[ k;Z \right]$-multiplier norm method, may be of some value in the study of other complex dispersive equations and systems with higher-order nonlinearity.
\end{rem}
	
	The rest of this paper is organized as follows. In Section \ref{section 2}, we prove some preliminary estimates which play an important role in the proof of trilinear estimate. In Section \ref{section 3}, trilinear estimate on Bourgain spaces is established by two methods, each with its own requirement on the Sobolev index $s$. We provide a counterexample to the trilinear estimate in Section \ref{section 4}. Finally, a proof for local well-posedness will be presented in Section \ref{section 5}.
	\section{Notations and preliminary estimates}\label{section 2}
	\hspace{1em}
	For a given function $g=g(x,t)$, let $\widehat{g}^{\left( x \right)}$ denotes the Fourier transform of $g$ with respect to the variable $x$, and $\widehat{g}$ denotes its full two-dimensional Fourier transform. We write,
	$$\widehat{D_{x}^{s}g}\doteq\left| \xi \right|^s\widehat{g}^{\left( x \right)}\left(  t,\xi \right)  ,\quad \widehat{J_{x}^{s}g}\doteq \left< \xi \right> ^s\widehat{g}^{\left( x \right)}\left( t,\xi \right).$$
	For $1 \le p, q \le \infty$, we define the mixed-norm spaces $L_t^q L_x^p$ and $L_x^p L_t^q$ and their time-localized version by,
	$$\lVert u \rVert _{L_t^q L_x^p} \doteq 
	\left( \int_{\mathbb{R}} \left( \int_{\mathbb{R}} |u(x,t)|^p \, dx \right)^{q/p} dt \right)^{1/q},\quad \lVert u \rVert _{L_{T}^{q}L_{x}^{p}}\doteq \left( \int_{-T}^{T}{\left( \int_{\mathbb{R}}{|}u\left( x,t \right) |^p\,dx \right)}^{q/p}dt \right) ^{1/q},$$
	$$\lVert u \rVert _{L_x^p L_t^q} \doteq 
	\left( \int_{\mathbb{R}} \left( \int_{\mathbb{R}} |u(x,t)|^q \, dt \right)^{p/q} dx \right)^{1/p},\quad \lVert u \rVert _{L_x^p L_T^q} \doteq 
\left( \int_{\mathbb{R}} \left( \int_{-T}^{T} |u(x,t)|^q \, dt \right)^{p/q} dx \right)^{1/p},$$
	with the usual modifications when $p=\infty$ or $q=\infty$. If $p=q$, we write $L_{x,t}^{p}=L_{x}^{p}L_{t}^{q}$ or $L_{t,x}^{p}=L_{t}^{q}L_{x}^{p}$. In addition, we introduce a modified phase function $\phi \left( \xi \right)$, which has the following equivalence relation in
	the related Bourgain-type space (for the proof, reader can refer Lemma 3.2 in \cite{esfahani2012local}):
	$$\lVert u \rVert _{X^{s,b}\left( \mathbb{R}^2 \right)}\sim \lVert \left< \xi \right> ^s\left< \left| \tau \right|-\phi \left( \xi \right)  \right> ^b\widehat{u}\left( \xi ,\tau \right) \rVert _{L_{\xi ,\tau}^{2}\left( \mathbb{R}^2 \right)},\quad \phi \left( \xi \right) :=\left| \xi \right|^3+\frac{k}{2}\left| \xi \right|.$$ This modified phase function helps us to estimate the resonance function(see \eqref{3.16}) and has close relation for the phase function of KdV equation. Moreover, since its third derivative is non-vanishing, we can derive the corresponding decay estimate via the standard Van der Corput argument. Since the case $k=-1$ is more challenging(when $k=1$, the modified phase function $\phi$ is monotone on each of the positive and negative half-lines and has no stationary point), we prove only the case $k=-1$ below. As a consequence, we will use $\phi \left( \xi \right) =\left| \xi \right|^3-\frac{1}{2}\left| \xi \right|$. Furthermore, we introduce the following modified unitary group for SOBE:
	$$U\left( t \right) g:=\int_{\mathbb{R}}{e^{i\left( x\xi +t\phi\left( \xi \right) \right)}\hat{g}\left( \xi \right) d\xi},$$
	and Fourier restriction operators:
	$$P^Nf:=\int_{\left| \xi \right|\ge N}{e^{ix\xi}\hat{f}\left( \xi \right) d\xi},\quad P_Nf:=\int_{\left| \xi \right|\le N}{e^{ix\xi}\hat{f}\left( \xi \right) d\xi},$$
	which are used to avoid the singularities in the frequency space.
	For $\rho>0$, we introduce a Fourier multiplier $F_{\rho}$, defined by,
	$$\widehat{F_{\rho} f}(\xi, \tau) \doteq \frac{\widehat{f}(\xi, \tau)}{\langle |\tau|-\phi(\xi) \rangle^{\rho}}.$$
	This kind of multiplier is first introduced by Kenig-Ponce-Vega\cite{kenig1993cauchy} for notational convenience, particularly in the multilinear estimates under the $X^{s,b}$ spaces. In addition, we denote $F_{\rho}f$ by $F_{\rho}$ as well. Throughout the paper, we write $A\les B$ if there exists a constant $C>0$, depending only on fixed parameters, such that $A\le CB$. We write $A\sim B$ if $A\le B$ and $B\le A$.\par Next, we recall the following well-known Van der Corput's lemma and the Hardy–Littlewood–Sobolev inequality, which will be used in our proof. For more details of these lemmas, interested reader can refer \cite{stein1993harmonic}.
	\begin{lem}\textbf{(Van der Corput)}\label{lem 2.1}
		Suppose $\phi$ is real-valued and smooth in $(a,b)$, and that $\left| \phi ^{\left( l \right)}\left( x \right) \right|\ge 1$ for all $x\in(a, b)$, $\psi \in C^1\left[ a,b \right] $. Then, one has,
		\be\label{2.1}
		\left| \int_a^b{e^{i\lambda \phi \left( x \right)}\psi \left( x \right) dx} \right|\le c_k\left| \lambda \right|^{-\frac{1}{l}}\left[ \left| \psi \left( b \right) \right|+\int_a^b{\left| \psi ^{\prime}\left( x \right) \right|dx} \right],
		\ee
		holds when $l=1$, $\phi^{\prime}$ is monotonic or $l\ge2$. The bound can be given by $c_l=5\cdot 2^{l-1}-2$.
	\end{lem}
	\begin{lem}\textbf{(Hardy–Littlewood–Sobolev)}\label{lem 2.2} For $0<\gamma <n$, $\ 1<p<q<\infty$, $\frac{1}{q}=\frac{1}{p}-\frac{n-\gamma}{n}$, one has,
		\be\label{2.2}
		\lVert f\ast\left( \left| y \right|^{-\gamma} \right) \rVert _{L^q\left( \mathbb{R}^n \right)}\le C_{p,q}\lVert f \rVert _{L^p\left( \mathbb{R}^n \right)}.
		\ee
	\end{lem}
In the next subsections, we will consider $L_t^q L_x^p$ and $L_x^p L_t^q$ type norms of the semigroup $U(t)$ associated with the SOBE.
	\subsection{ Strichartz estimates}
	\hspace{1em}
	First, we estimate $L_t^q L_x^p$-type norms.
		Recall that $\phi \left( \xi \right) =\left| \xi \right|^3-\frac{1}{2}\left| \xi \right|$, the following lemma gives the decay estimate for this modified phase function of SOBE. 
	\begin{lem}\label{lem2.4}(\textbf{Decay estimate}) Let, $$G\left( x,t \right) :=\int_{\mathbb{R}}{e^{it\phi\left( \xi \right) +ix\xi}}d\xi,$$
		then for any $t\in \mathbb{R}\setminus\left\{ 0 \right\}$ , one has,
		\begin{equation}\label{2.3}
		\underset{x\in \mathbb{R}}{sup}\left| G\left( x,t \right) \right|\le C_{\phi}\left| t \right|^{-\frac{1}{3}}.
		\end{equation}
	\end{lem}
	\begin{proof}
		First, by $\overline{G\left( x,t \right) }=G\left( -x,-t \right)$, one can observe that $\left| G\left( x,t \right) \right|=\left| G\left( -x,-t \right)  \right|$. Thus, it suffices to prove \eqref{2.3} only for $t>0$. Using $\xi=t^{-\frac13}\eta$, we write,
		\begin{equation*}
		\begin{aligned}
		G\left( x,t \right) =&t^{-\frac{1}{3}}\int_{\mathbb{R}}{e^{i\left( \left| \eta \right|^3+xt^{-\frac{1}{3}}\eta -\frac{t^{\frac{2}{3}}}{2}\left| \eta \right| \right)}d\eta}\\
		=&t^{-\frac{1}{3}}\left[ \int_0^{+\infty}{e^{i\left( \eta ^3+\left( a-b \right) \eta \right)}d\eta}+\int_0^{+\infty}{e^{i\left( \eta ^3-\left( a+b \right) \eta \right)}d\eta} \right],
		\end{aligned}
		\end{equation*}
		with $a=xt^{-\frac13}$, $b=\frac{t^{\frac23}}{2}$.
     Hence, we only need to establish that both integrals in parentheses are bounded. More generally, we prove that for any $c\in\mathbb{R}$, the following Airy-type integral,
	$$I\left( c \right) :=\int_0^{+\infty}{e^{i\left( \eta ^3+c\eta \right)}d\eta}$$
	is bounded. Let $\phi_0(\eta)={\eta}^3+c\eta$, a direct computation yields $\left| \phi _0^{\prime\prime\prime} \right|=6\ge 1$. Then, for large $N$, one can apply the third-order Van der Corput's lemma \ref{lem 2.1} with $\lambda=1$, $\psi\equiv1$, and obtain $\left| \int_0^N{e^{i\left( \eta ^3+c\eta \right)}d\eta} \right|\le C_0$. It follows that $I(c)\le C_0$ by letting $N\rightarrow \infty$. Therefore, we have $|G(x,t)|\le2C_0 t^{-\frac13}$.
    \end{proof}
    By the decay estimate, we can obtain the following lemma.
	\begin{lem}\label{lem2.5}
		For any $p\ge2$, $\frac{1}{p}+\frac{1}{p^{\prime}}=1$, one has,
		\be\label{2.4}
		\lVert U\left( t \right) g \rVert _{L_{x}^{p}}\lesssim \left| t \right|^{-\frac{1}{3}\left( 1-\frac{2}{p} \right)}\lVert g \rVert _{L^{p^{\prime}}}.
		\ee
		\begin{proof}
			First, combining the fact $U\left( t \right) g\left( x \right) =\left( G\left( \cdot ,t \right) *g \right) \left( x \right) $, Young's inequality and \eqref{2.3} yields
			\begin{equation}\label{2.5}
			\lVert U\left( t \right) g \rVert _{L_{x}^{\infty}}\le \lVert G\left( x,t \right) \rVert _{L_{x}^{\infty}}\lVert g \rVert _{L^1}\lesssim\left| t \right|^{-\frac{1}{3}}\lVert g \rVert _{L^1}.
			\end{equation} 
			Moreover, by Plancherel’s equality, it can be checked that
			\be\label{2.6}
			\lVert U\left( t \right) g \rVert _{L_{x}^{2}}=\left\lVert \left( e^{it\phi\left( \xi \right)}\widehat{g}\left( \xi \right) \right) ^{\lor}\left( x,t \right) \right\rVert _{L_{x}^{2}}\sim\lVert e^{it\phi\left( \xi \right)}\widehat{g}\left( \xi \right) \rVert _{L_{\xi}^{2}}\sim\lVert g \rVert _{L^2}.
			\ee
			We now define the analytic family of operators: $T_{\theta}g:=|t|^{\frac{\theta}{3}}U\left( t \right)g$. Applying complex interpolation(see \cite{bergh1976j}) between the lines $Re(\theta)=0$ and $Re(\theta)=1$, and using \eqref{2.5}, \eqref{2.6}, we have
			$$\lVert U\left( t \right) g \rVert _{L_{x}^{p_{\theta}}}\lesssim\left| t \right|^{-\frac{\theta}{3}}\lVert g \rVert _{L^{q_{\theta}}},$$
			where $\frac{1}{p_{\theta}}=\frac{1-\theta}{2}+\frac{\theta}{\infty}$, $\frac{1}{q_{\theta}}=\frac{1-\theta}{2}+\frac{\theta}{1},$ which is equivalent to \eqref{2.4}.
		\end{proof}
	\end{lem}
	Next, with the above estimate, by standard TT* argument, we are able to prove the following Strichartz estimates for SOBE.
	\begin{lem}\label{lem2.6}(\textbf{Strichartz estimates}) For $p\ge2$, we call a pair $(p,q)$ admissible if,
		\be\label{2.7}
		\frac2p+\frac6q=1.
		\ee
		Then, for any admissible pair $(p,q)$, one has,               
		\be\label{2.8}
		\lVert U\left( t \right) g \rVert _{L_{t}^{q}L_{x}^{p}}\lesssim\lVert g \rVert _{L^2}.
		\ee
	\end{lem}
	\begin{proof}
		First, let $U^{*}\left( t \right)$ be the duality of $U(t)$, it can be checked that,
		$$U^{*}f\left( t,\cdot \right) =\int_{\mathbb{R}}{U\left( -t \right) f\left( t,\cdot \right) dt},\quad UU^{*}f\left( t,\cdot \right) =\int_{\mathbb{R}}{U\left( \tau -t \right) f\left( \tau,\cdot \right) d\tau}.$$   To prove \eqref{2.8}, it suffices to prove $U(t)$ is bounded. Then, by the standard $TT^{*}$ argument, this reduces to proving the boundedness of $U$ or $UU^{*}$. Next, we show $UU^{*}$ is bounded. More precisely, we will prove,
		\be\label{2.9}
		\lVert UU^*f \rVert _{L_{t}^{q}L_{x}^{p}}=\Big\lVert \int_{\mathbb{R}}{U\left( t-\tau \right) f\left( \tau ,\cdot \right) d\tau} \Big\rVert _{L_{t}^{q}L_{x}^{p}}\lesssim\lVert f \rVert _{L_{t}^{q^{\prime}}L_{x}^{p^{\prime}}},
		\ee
		where $(p^{\prime},q^{\prime})$  is the conjugate pair of $(p,q)$. Applying \eqref{2.4}, we can obtain,
		\be\label{2.10}
		\begin{aligned}
		\Big\lVert \int_{\mathbb{R}}{U\left( t-\tau \right) f\left( \tau ,\cdot \right) d\tau} \Big\rVert _{L_{t}^{q}L_{x}^{p}}&=\Big\lVert \int_{\mathbb{R}}{\lVert U\left( t-\tau \right) f\left( \tau ,\cdot \right) \rVert _{L_{x}^{p}}d\tau} \Big\rVert _{L_{t}^{q}}\\
		&\lesssim\Big\lVert \int_{\mathbb{R}}{\left| t-\tau \right|^{-\frac{1}{3}\left( 1-\frac{2}{p} \right)}\lVert f\left( \tau ,\cdot \right) \rVert _{L_{x}^{p^{\prime}}}d\tau} \Big\rVert _{L_{t}^{q}}\\
		&=\Big\lVert \int_{\mathbb{R}}{\lVert f\left( \tau ,\cdot \right) \rVert _{L_{x}^{p^{\prime}}}*\left| \tau \right|^{-\frac{1}{3}\left( 1-\frac{2}{p} \right)}} \Big\rVert _{L_{t}^{q}}\lesssim\lVert f \rVert _{L_{t}^{q^{\prime}}L_{x}^{p^{\prime}}},
	\end{aligned}
	\ee
where \eqref{2.7} and the Hardy–Littlewood–Sobolev inequality \eqref{2.2} were used in the final step.\end{proof}
We record a special case of \eqref{2.8} for later use. That is, when $p=q=8$, one has,
\be\label{2.11}
\|U(t)g\|_{L^8_tL^8_x}\les\|g\|_{L^2}.
\ee
\subsection{Kato smoothing effect and maximal funtion estimates}
\hspace{1em}
	In this subsection, we will turn to the $L_x^q L_t^p$-type norms. First, we establish the following Kato smoothing estimate. Recall that the modified phase function $\phi(\xi)$ has two stationary points at a nonzero frequency, $\xi =\pm \frac{1}{\sqrt{6}}$. Hence the global-in-time Kato smoothing estimate may fail when the full frequency range is considered. We therefore establish the following two versions of the Kato smoothing estimate.
	\begin{lem}\label{lem 2.6}(i) \textbf{Local-in-time, full-frequency version:} For any $0<T<2$, one has,
		\be\label{2.12}
		\lVert D_xU\left( t \right) g \rVert _{L_{x}^{\infty}L_{T}^{2}} \lesssim \lVert g \rVert _{L^2},
		\ee
		and,
		\be\label{2.13}
		\lVert J_xU\left( t \right) g \rVert _{L_{x}^{\infty}L_{T}^{2}} \lesssim \lVert g \rVert _{L^2}.
		\ee
		(ii) \textbf{Global-in-time, high-frequency version:} For any fixed $N\ge1$, we have,
		\be\label{2.14}
		\lVert D_xP^NU\left( t \right) g \rVert _{L_{x}^{\infty}L_{t}^{2}} \lesssim \lVert g \rVert _{L^2}.
		\ee
	\end{lem}
	\begin{proof}
		Firstly, for fixed $N\ge1$, we decompose $U(t)g$ as $U(t)g=P^NU(t)g+P_NU(t)g$. Then, for $|\xi|\ge N\ge1>\frac{1}{\sqrt{6}}$, one can check that $\eta=\phi(\xi)=\left| \xi \right|^3-\frac{1}{2}\left| \xi \right|$ is strictly monotone, hence invertible, on each of the intervals $(N,+\infty)$ and $(-\infty,-N)$. Let us denote the corresponding inverse functions by $\xi=\eta_{1}^{-1}\left(\eta\right)$ and $\xi=\eta _{2}^{-1}\left(\eta\right)$, respectively. Thus, one has,
		\begin{equation*}
		\begin{aligned}
		P^{N}U\left( t \right) g&=\int_N^{+\infty}{e^{i\left( x\xi +t\eta \right)}\hat{g}\left( \xi \right) d\xi}+\int_{-\infty}^{-N}{e^{i\left( x\xi +t\eta \right)}\hat{g}\left( \xi \right) d\xi}\\
		&=\check{h}_{1}^{(\eta_1)}+\hat{h}_{2}^{(\eta_2)},
		\end{aligned}
		\end{equation*}
		where $h_1=\chi_{\eta_1\ge \phi(N)}e^{ix{\eta_1}^{-1}}\hat{g}\left( {\eta_1}^{-1} \right) \frac{1}{{\eta_1}^{\prime}}$, $h_2=\chi_{\eta_2\le -\phi(-N)}e^{ix{\eta_2}^{-1}}\hat{g}\left( {\eta_2}^{-1} \right) \frac{1}{{\eta_2}^{\prime}}$, $\chi$ denotes the indicator function. Hence, by Plancherel’s equality, we have,
		\begin{equation*}
		\begin{aligned}
		\lVert \check{h}_1^{\left( \eta _1 \right)} \rVert _{L_{t}^{2}}^{2}\sim\lVert h_1 \rVert _{L_{\eta_1}^{2}}^{2}&=\int_{\mathbb{R}}{\left| \chi_{\eta_1\ge \phi(N)}e^{ix{\eta_1}^{-1}}\hat{g}\left( {\eta_1}^{-1} \right) \frac{1}{{\eta_1}^{\prime}} \right|}^2d\eta _1\\
		&\le \int_{\phi(N)}^{+\infty}\left| \hat{g}\left( {\eta_1}^{-1} \right) \frac{1}{{\eta_1}^{\prime}} \right|^2d\eta_1\\
		&=\int_{N}^{+\infty}{\left| \hat{g}\left( \xi \right) \frac{1}{{\eta_1}^{\prime}\left( \xi \right)} \right|^2{\eta_1}^{\prime}\left( \xi \right) d\xi}\sim \int_N^{+\infty}{\frac{\left| \hat{g}\left( \xi \right) \right|^2}{\left| \xi \right|^2}d\xi}\les\lVert g \rVert _{\dot{H}^{-1}}^2.
		\end{aligned}
		\end{equation*}
		Similarly, one has $\lVert h_2 \rVert _{L_{\eta_2}^{2}}^{2}\lesssim\lVert g \rVert _{\dot{H}^{-1}}^2.$
		Therefore, by Minkowski’s inequality, we can conclude that,
		$$\lVert P^{N}U\left( t \right) g \rVert _{L_{t}^{2}}\le\lVert h_1 \rVert _{L_{\eta_1}^{2}}+\lVert h_2 \rVert _{L_{\eta_2}^{2}}\les\lVert g \rVert _{\dot{H}^{-1}},$$
		which is exactly estimate \eqref{2.14}. Next, to prove \eqref{2.12} and \eqref{2.13}, it suffices to show,
		\be\label{2.15}
		\lVert P_NJ_xU\left( t \right) g \rVert _{L_{x}^{\infty}L_{T}^{2}} \lesssim \lVert g \rVert _{L^2}.
		\ee
		for any $0<T<2$ and fiexd $N$. A straightforward estimate gives,
		\be\label{2.16}
		\lVert P_NJ_xU\left( t \right) g \rVert _{L_{T}^{2}}^{2}=\int_{-T}^T{\left| \int_{-N}^N{\left< \xi \right>e^{ix\xi +t\phi}\widehat{g}\left( \xi \right) d\xi} \right|^2}dt\le 2T\int_{-N}^N{\left< \xi \right>^2\left| \widehat{g}\left( \xi \right) \right|^2d\xi}\le 4\left<N\right>^2\lVert g \rVert _{L^2}^{2},
		\ee
		which completes the proof.
	\end{proof}
Next, we prove a Fourier restriction type estimate, which will also be used later.
\begin{lem}\label{lem 2.7} For any $0<T<2$, one has,
	\be\label{2.17}
	\lVert U\left( t \right) g \rVert _{L_{x}^{4}L_{T}^{\infty}}\les\lVert g \rVert _{H^{\frac14}}.
	\ee
\end{lem}
\begin{proof}
	For fixed $N\ge1$, we write $U(t)g=P^NU(t)g+P_NU(t)g$. By Theorem in \cite{kenig1991oscillatory}, one has,
	\be\label{2.18} 
	\lVert P^NU\left( t \right) g \rVert _{L_{x}^{4}L_{t}^{\infty}}^{2}\les\int_{|\xi|\ge N}{\left| \widehat{g}\left( \xi \right) \right|^2\left| \frac{\phi ^{\prime}\left( \xi \right)}{\phi ^{\prime\prime}\left( \xi \right)} \right|^{\frac{1}{2}}d\xi}\les\lVert g \rVert _{H^{\frac{1}{4}}}^2.
	\ee
	To estimate the low frequency part, we first consider $G_N\left( x,t \right) :=\int_{\left| \xi \right|\le N}{e^{it\phi \left( \xi \right) +ix\xi}d\xi}$. For $|\xi|\le N$, one has $|\phi^{\prime}|\le C_N:=3N^2-\frac12$. Thus, for any $|x|\ge4C_N$, $|\xi|\le N$, we have,
	\be\label{2.19}
	\left| t\phi ^{\prime}\left( \xi \right) +x \right|\ge \left| x \right|-2C_N\ge \frac{\left| x \right|}{2}.
	\ee
	Hence, by Van der Corput's lemma \ref{lem 2.1}, one has,
	\be\label{2.20}
	\underset{|t|\le T}{sup}\left| G_N\left( x,t \right) \right|\les\frac{1}{\left| x \right|}\sim\frac{1}{\left< x \right>},
	\ee
	provided that $|x|\ge4C_N\ge10$. For $|x|\le4C_N$, $|\xi|\le N$, a direct estimate yields,
	\be\label{2.21}
	\underset{|t|\le T}{sup}\left| G_N\left( x,t \right) \right|\le 2N\le\frac{2N\left<4C_N\right>}{\left< x \right>}.
	\ee
	Combining \eqref{2.20} and \eqref{2.21} we can obtain that for any $x\in\mathbb{R}$, one has $\underset{|t|\le T}{sup}\left| G_N\left( x,t \right) \right|\les\frac{1}{\left< x \right>}$. Therefore, by Young's inequality, we have,
	\begin{equation*}
	\begin{aligned}
	\Big\lVert \underset{\left| t \right|\le T}{sup}P_NU\left( t \right) g \Big\rVert _{L_{x}^{4}}=&\Big\lVert \underset{\left| t \right|\le T}{sup}\int_{\mathbb{R}}{G_N\left( x-y,t \right) g\left( y \right) dy} \Big\rVert _{L_{x}^{4}}\\
	\les&\lVert \int_{\mathbb{R}}{\frac{g\left( y \right)}{\left< x-y \right>}dy} \rVert _{L_{x}^{4}}\le\lVert \left< x \right> ^{-1} \rVert _{L^{\frac{4}{3}}}\lVert g \rVert _{L^2}\les\lVert g \rVert _{L^2}\le\lVert g \rVert _{H^{\frac{1}{4}}}.
	\end{aligned}
	\end{equation*}
	This completes the proof.
\end{proof}
	Finally, the following lemma gives the estimate on $L_{x}^{2}L_{T}^{\infty}$ norm for $U(t)$, which is crucial for controlling the derivative nonlinearity in the SOBE.
	\begin{lem}\label{lem 2.8}
		For any $0<T<2$ and $s>\frac{3}{4}$, one has,
		\be\label{2.22}
		\lVert U\left( t \right) g \rVert _{L_{x}^{2}L_{T}^{\infty}}\le C\lVert g \rVert _{H^s}.
		\ee
	\end{lem}
To proof this Lemma, we apply the Littlewood–Paley decomposition to $U(t)g$. Let $\eta(\xi)$ be an even $C^{\infty}_0$ function such that $\eta\equiv1$ for $|\xi|\le1$ and $supp\ \eta\subset\left[ -2,2 \right]$. We then define $\psi(\xi):=\eta(\xi)-\eta(2\xi)$, $\psi_0(\xi):=\eta(\xi)$, and $\psi_k(\xi):=\psi(2^{-k}\xi)$ for $k\in\mathbb{N}^+$. Thus, $\left\{ \psi _k \right\} _{k=0}^{\infty}$ forms an inhomogeneous Littlewood–Paley decomposition, with the associated projections defined as follows:
\be\label{2.23}
\widehat{\varDelta _0g}:=\psi _0\left( \left| \xi \right| \right) \widehat{g}\left( \xi \right) ,\quad \widehat{\varDelta _kg}:=\psi _k\left( \left| \xi \right| \right) \widehat{g}\left( \xi \right),\quad supp\psi_k\subset\left[ 2^{k-1},2^{k+1} \right],\quad k\in\mathbb{N}^+.
\ee
Next, notice that $\varDelta _kU\left( t \right) g=I_k\left( \cdot ,t \right) *g\left( \cdot \right)$, where,
\be\label{2.24}
I_k\left( x,t \right) :=\int_{\mathbb{R}}{\psi _k\left( \xi \right) e^{i\left( x\xi +t\phi \left( \xi \right) \right)}}d\xi.
\ee
Then, for any $|t|\le2$, we estimate $I_k$ via the following function.
\begin{lem}\label{lem 2.9} For any $k\ge1$, $|t|\le2$, and $I_k$ as defined in \eqref{2.24}, one has,
\be\label{2.25}
I_k\left( x,t \right)\les h_k\left( x \right) :=\left\{ \begin{array}{ll}
	2^k, &if \left| x \right|\le1,\\
	2^{\frac{k}{2}}\left| x \right|^{-\frac{1}{2}}, &if\ 1\le\left| x \right|\le C_12^{2k},\\
	2^{-k}{|x|}^{-2}, &if\ \left| x \right|\ge C_12^{2k},\\
\end{array} \right.
\ee
where $C_1=16C_2$, $C_2$ is a constant such that $\left| 3\xi ^2-\frac{1}{2} \right|\le C_2\xi ^2$ holds for $|\xi|\ge1$. In addition, for $k=0$, we have,
\be\label{2.26}
I_0(x,t)\les\frac{1}{1+x^2}.
\ee
\end{lem}
	\begin{proof}(\textbf{proof of Lemma \ref{lem 2.9}})
	 First, we will consider $k\ge1$ and write,
	 $$I_k\left( x,t \right) =\int_{2^{k-1}}^{2^{k+1}}{\psi _k\left( \xi \right) e^{i\left( t\phi \left( \xi \right) +x\xi \right)}d\xi}+\int_{-2^{k+1}}^{-2^{k-1}}{\psi _k\left( \xi \right) e^{i\left( t\phi \left( \xi \right) +x\xi \right)}d\xi}:=I_{k}^{+}\left( x,t \right)+I_{k}^{-}\left( x,t \right).$$
	 Next, we estimate only $I_{k}^{+}\left( x,t \right)$ since the estimate for $I_{k}^{-}\left( x,t \right)$ is analogous. 
	 \begin{itemize}
	 
	 \item {\boldmath\textbf{If $\left| x \right|\ge C_12^{2k}$.}}\ By $|\xi|\le2^{k+1}$ and $|t|\le2$, we have,
    \be\label{2.27}
    |t\phi^{\prime}|=|t(3\xi^2-\frac12)|\le C_2|t\xi^2|\le8C_2 2^{2k}.
    \ee
    Choose $C_1:=16C_2$. Then for any $|x|\ge C_12^{2k}$, one has,
    \be\label{2.28}
    |\varPhi^{\prime}(\xi)|=|t\phi^{\prime}(\xi)+x|\ge|x|-|t\phi^{\prime}(\xi)|\ge\frac{|x|}{2},
    \ee                          
     where $\varPhi \left( \xi \right) :=x\xi +t\phi$. Thus, integrating by parts twice yields,
     \be\label{2.29}
     I_{k}^{+}\left( x,t \right) =\int_{2^{k-1}}^{2^{k+1}}{e^{i\varPhi}\left( -\frac{\psi _k^{\prime\prime}}{(\varPhi ^{\prime})^2}+\frac{\psi _k\varPhi ^{\prime\prime\prime}}{(\varPhi ^{\prime})^3}+\frac{3\psi _k^{\prime}\varPhi ^{\prime\prime}}{(\varPhi ^{\prime})^3}-\frac{3\psi _k(\varPhi ^{\prime\prime})^2}{(\varPhi ^{\prime})^4} \right)}d\xi.
     \ee
     Using $\lVert \psi _k^{\left( j \right)} \rVert _{L^1}\les2^{\left( 1-j \right) k}$, $|\varPhi^{\prime}(\xi)|\ge\frac{|x|}{2}$ and $|x|\ge C_12^{2k}$, we obtain,
     \be\label{2.30}
     \begin{aligned}
     	|I_{k}^{+}\left( x,t \right)|\les& \frac{\lVert \psi _k^{\prime\prime} \rVert _{L^1}}{\left| x \right|^2}+\frac{\lVert \psi _k \rVert _{L^1}\lVert \varPhi ^{\prime\prime\prime} \rVert _{L^{\infty}}}{\left| x \right|^3}+\frac{\lVert \psi _k^{\prime} \rVert _{L^1}\lVert \varPhi ^{\prime\prime} \rVert _{L^{\infty}}}{\left| x \right|^3}+\frac{\lVert \psi _k \rVert _{L^1}\lVert \varPhi ^{\prime\prime} \rVert _{L^{\infty}}^{2}}{\left| x \right|^4}\\
     	\les&\frac{2^{-k}}{|x|^2}+\frac{2^k}{|x|^3}+\frac{2^k}{|x|^3}+\frac{2^{3k}}{|x|^4}\les\frac{2^{-k}}{|x|^2}.
     \end{aligned}
     \ee
     \item {\boldmath\textbf{If $1\le\left| x \right|\le C_12^{2k}$.}}\ For any $k\ge1$, the phase function $\phi$ is invertible. Hence, with the change of variables, $v=\phi(\xi)$, i.e. $\xi=\phi^{-1}(v):=\zeta(v)$, we have,
     \be\label{2.31}
     I_{k}^{+}\left( x,t \right) =\int_{\phi \left( 2^{k-1} \right)}^{\phi \left( 2^{k+1} \right)}{e^{i\left( tv+x\zeta \left( v \right) \right)}\psi _k\left( \zeta \left( v \right) \right) \zeta ^{\prime}\left( v \right) dv}.
     \ee
     Recalling that $|\xi|\sim2^k$, one has,
     \be\label{2.32}
     \zeta ^{\prime}\left( v \right) =\frac{1}{\phi ^{\prime}\left( \xi \right)}\sim2^{-2k},\quad \zeta ^{\prime\prime}\left( v \right) =-\frac{\phi ^{\prime\prime}\left( \xi \right)}{\left( \phi ^{\prime}\left( \xi \right) \right) ^3}\sim2^{-5k}.
     \ee
     For $1\le|x|\le C_12^{2k}$ and $\zeta=\zeta \left( v \right)$, combining \eqref{2.32} and Van der Corput's lemma \ref{lem 2.1} yields,
     \be\label{2.33}
     \begin{aligned}
     \left| I_{k}^{+}\left( x,t \right) \right|\les&\left( 2^{-5k}\left| x \right| \right) ^{-\frac{1}{2}}\int_{\phi \left( 2^{k-1} \right)}^{\phi \left( 2^{k+1} \right)}{\left| \frac{d\left[ \psi _k\left( \zeta  \right) \zeta ^{\prime} \right]}{dv} \right|}dv\\
     =&2^{\frac{5k}{2}}{|x|}^{-\frac12}	\int_{\phi \left( 2^{k-1} \right)}^{\phi \left( 2^{k+1} \right)}{\left| \psi _k^{\prime}\left( \zeta \right) \left( \zeta ^{\prime} \right) ^2 \right|+\left| \psi _k\left( \zeta \right) \zeta ^{\prime\prime} \right|}dv\\
     =&2^{\frac{5k}{2}}{|x|}^{-\frac12}\int_{2^{k-1}}^{2^{k+1}}{\left( 2^{-4k}\left| \psi _k^{\prime}\left( \xi \right) \right|+2^{-5k}\left| \psi _k\left( \xi \right) \right| \right) \left| \phi ^{\prime}\left( \xi \right) \right|d\xi}\\
     \les&2^{\frac{5k}{2}}{|x|}^{-\frac12}2^{2k}(2^{-4k}\|\psi^{\prime}_k(\xi)\|_{L^1}+2^{-5k}\|\psi_k(\xi)\|_{L^1})\les2^{\frac{k}{2}{|x|}^{-\frac12}}.
     \end{aligned}
     \ee
     \item {\boldmath\textbf{If $\left| x \right|\le1$.}}\ In this case, a direct estimate gives,
     \be\label{2.34}
     |I_k^+(x,t)|\le\int_{2^{k-1}}^{2^{k+1}}{d\xi}\les2^k,
     \ee
    \end{itemize}which completes the proof of estimate \eqref{2.25}. For $k=0$, by considering $|x|\les1$ and $|x|\gtrsim 1$, and using estimates similar to \eqref{2.34} and \eqref{2.29}, \eqref{2.26} can be obtained. \end{proof}
For later use, we note that \eqref{2.25} together with a direct computation gives,
\be\label{2.35}
\|h_k\|_{L^1}\les2^{\frac{3k}{2}}.
\ee
Now, with the estimates \eqref{2.25} and \eqref{2.26}, we turn to prove Lemma \ref{lem 2.8}.
\begin{proof}(\textbf{proof of Lemma \eqref{lem 2.8}}) First, we estimate $\lVert \varDelta _kU\left( t \right) g \rVert _{L_{x}^{2}L_{T}^{\infty}}$ for $k\ge0$. By \eqref{2.26} and Young's inequality, one has,
	\be\label{2.36} 
	\lVert \varDelta _0U\left( t \right) g \rVert _{L_{x}^{2}L_{T}^{\infty}}=\lVert I_0\left( \cdot ,t \right) *g\left( \cdot \right) \rVert _{L_{x}^{2}L_{T}^{\infty}}\le \Big\lVert \frac{1}{1+x^2} \Big\rVert _{L^2}\lVert g \rVert _{L^2}\les \lVert g \rVert _{L^2}.
	\ee
	For $k\ge1$, we will show,
	\be\label{2.37}
	\lVert \varDelta _kU\left( t \right) g \rVert _{L_{x}^{2}L_{T}^{\infty}}\les2^{\frac{3k}{4}}\lVert g \rVert _{L^2}.
	\ee
	By the standard $TT^{*}$ argument, to prove \eqref{2.37}, it suffices to show one of the following estimates holds.
	\be\label{2.38}
	\Big\lVert \int_{-T}^T{\varDelta _kU\left( -t \right) f\left( \cdot ,t \right)}dt \Big\rVert _{L^2}\les2^{\frac{3k}{4}}\lVert f \rVert _{L_{x}^{2}L_{T}^{1}},
	\ee
	\be\label{2.39}
	\Big\lVert \int_{-T}^T{\varDelta _kU\left( t-\tau \right) f\left( \cdot ,\tau \right)}d\tau \Big\rVert _{L_{x}^{2}L_{T}^{\infty}}\les2^{\frac{3k}{2}}\lVert f \rVert _{L_{x}^{2}L_{T}^{1}}.
	\ee
	Next, we prove \eqref{2.39}. By estimate \eqref{2.25}, \eqref{2.35} and Young's inequality, we obtain,
	\be\label{2.40}
	\begin{aligned}
		\Big\lVert \int_{-T}^T{\varDelta _kU\left( t-\tau \right) f\left( \cdot ,\tau \right)}d\tau \Big\rVert _{L_{x}^{2}L_{T}^{\infty}}=&\Big\lVert \int_{-T}^T{I_k\left( \cdot ,t-\tau \right) *f\left( \cdot ,\tau \right)}d\tau \Big\rVert _{L_{x}^{2}L_{T}^{\infty}}\\
		\le&\lVert h_k\left( \cdot \right) *\int_{-T}^T{f\left( \cdot ,\tau \right) d\tau} \rVert _{L^2}\\
		\le&\lVert h_k \rVert _{L^1}\Big\lVert \int_{-T}^T{f\left( \cdot ,\tau \right) d\tau} \Big\rVert _{L^2}\les2^{\frac{3k}{2}}\lVert f \rVert _{L_{x}^{2}L_{T}^{1}}.
	\end{aligned}
    \ee
    This proves \eqref{2.37}. Then, for $k\ge1$, let us write,
    \be\label{2.41}
    \varDelta _kU\left( t \right) g=\varDelta _kU\left( t \right) \sum_{j=0}^{\infty}{\varDelta _jg}=\sum_{j=-2}^2{\varDelta _kU\left( t \right) \varDelta _{j+k}g},
    \ee
    where we define $\varDelta _j=0$ if $j<0$. Therefore, by \eqref{2.36}, \eqref{2.37} and \eqref{2.41}, for any $s>\frac34$, we conclude that,
    \be\label{2.42}
    \begin{aligned}
    \lVert U\left( t \right) g \rVert _{L_{x}^{2}L_{T}^{\infty}}\le& \lVert \varDelta _0U\left( t \right) g \rVert _{L_{x}^{2}L_{T}^{\infty}}+\sum_{j=-2}^{j=2}{\sum_{k=1}^{\infty}{\lVert \varDelta _kU\left( t \right) \varDelta _{j+k}g \rVert _{L_{x}^{2}L_{T}^{\infty}}}}\\
    \les&\lVert g \rVert _{L^2}+\sum_{j=-2}^{j=2}{\sum_{k=1}^{\infty}{2^{\frac{3k}{4}}\lVert \varDelta _{k+j}g \rVert _{L^2}}}\\
    \les&\lVert g \rVert _{L^2}+\sum_{l=0}^{\infty}{2^{\frac{3l}{4}}\lVert \varDelta _lg \rVert _{L^2}}\\
    \le&\lVert g \rVert _{L^2}+\left( \sum_{l=0}^{\infty}{2^{2\left( \frac{3}{4}-s \right) l}} \right) ^{\frac{1}{2}}\left( \sum_{l=0}^{\infty}{2^{2sl}\lVert \varDelta _lg \rVert _{L^2}^{2}} \right) ^{\frac{1}{2}}\les\|g\|_{H^s},
    \end{aligned}
    \ee
    where we used Cauchy-Schwarz inequality in the final step. The proof is now complete.
\end{proof}
	\subsection{Fourier multiplier $F_\rho$}
	\hspace{1em}
	By the transference principle(see \cite{tao2006nonlinear}), the $L^pL^q$-type estimates for $F_{\rho}$ can be transferred to the $X^{s,b}$ framework, which will serve as the main tools for establishing the trilinear estimate. First, we estimate the low-frequency part by the following lemma.
	\begin{lem}\label{lem 2.10}
		Let $P_N$ be the fourier restriction operator defined by $P_Nf:=\int_{\left| \xi \right|\le N}{e^{ix\xi}\hat{f}\left( \xi \right) d\xi}$. Then, for any $\rho >\frac{1}{2}$, and fixed $N_0>0$, one has,
		\begin{equation}\label{2.43}
		\lVert P_{N_0}F_{\rho} \rVert _{L_{x}^{2}L_{t}^{\infty}}\lesssim\lVert f \rVert _{L_{\xi,\tau}^{2}}.
		\end{equation}
	\end{lem}
	\begin{proof}
		First, we observe that $K_{N_0}(\xi,\tau):=\chi _{\left| \xi \right|\le N_0}(\frac{\left< \tau \right>}{\left< \left| \tau \right|-\phi \left( \xi \right) \right>})^{\rho}$ is bounded for fixed $N_0$ and $\rho>\frac12$. Thus, for any $\rho>\frac{1}{2}$ and $t\in\mathbb{R}$, by Plancherel's equality and Cauchy-Schwarz inequality, we have,
		\begin{equation*}
		\begin{aligned}
		\lVert P_{N_0}F_{\rho} \rVert _{L_{x}^{2}}\sim&\Big\lVert \int_{\mathbb{R}}{\frac{f\left( \xi ,\tau \right) e^{it\tau}}{\left< \tau \right> ^{\rho}}K_{N_0}d\tau} \Big\rVert _{L_{\xi}^{2}}\\
		\les&\Big\lVert \int_{\mathbb{R}}{\left| \frac{f\left( \xi ,\tau \right)}{\left< \tau \right> ^{\rho}} \right|d\tau} \Big\rVert _{L_{\xi}^{2}}\le\Big\lVert \lVert f\left( \xi ,\tau \right) \rVert _{L_{\tau}^{2}}\lVert \left< \tau \right> ^{-\rho} \rVert _{L_{\tau}^{2}} \Big\rVert _{L_{\xi}^{2}}\lesssim\lVert f \rVert _{L_{\xi,\tau}^{2}},
		\end{aligned}
		\end{equation*}
		which proves \eqref{2.43}.
	\end{proof}
Next, we turn to the high-frequency part. By the standard transference principle, the following lemmas hold.
	\begin{lem}\label{lem 2.11}
		For any $\rho >\frac{1}{2}$, $\delta>0$ and $\underset{t}{supp}F_{\rho}\subset \left[ -2,2 \right]$, one has, \be\label{2.44}
		\lVert J_xF_{\rho} \rVert _{L_{x}^{\infty}L_{t}^{2}}\lesssim\lVert f \rVert _{L_{\xi,\tau}^{2}},
		\ee
		\be\label{2.45}
		\lVert J_{x}^{-\frac{1}{4}}F_{\rho} \rVert _{L_{x}^{4}L_{t}^{\infty}}\lesssim\lVert f \rVert _{L_{\xi,\tau}^{2}}.
		\ee
		\be\label{2.46}
		\lVert J_{x}^{-(\frac34+\delta)}F_{\rho} \rVert _{L_{x}^{2}L_{t}^{\infty}}\lesssim \lVert f \rVert _{L_{\xi,\tau}^{2}}.
		\ee
	\end{lem}
	\begin{proof}
		First, we prove \eqref{2.44}. Using the change of variable $\lambda_1=\tau -\phi \left( \xi \right)$, $\lambda_2=\tau +\phi \left( \xi \right)$, we write,\begin{equation*}
		\begin{aligned}
		F_{\rho}&=\int_{{\mathbb{R}}^2}{{\frac{f\left( \xi ,\tau \right)}{\left< \left| \tau \right|-\phi \left( \xi \right) \right> ^{\rho}}e^{i\left( x\xi +t\tau \right)}d\xi d\tau}}\\
		&=\int_0^{+\infty}{\int_{\mathbb{R}}{\frac{f\left( \xi ,\tau \right)}{\left< \tau -\phi\left( \xi \right) \right> ^{\rho}}e^{i\left( x\xi +t\tau \right)}d\xi d\tau}}+\int^{0}_{-\infty}{\int_{\mathbb{R}}{\frac{f\left( \xi ,\tau \right)}{\left< \tau +\phi\left( \xi \right) \right> ^{\rho}}e^{i\left( x\xi +t\tau \right)}d\xi d\tau}}\\
		&=\int_{-\phi\left( \xi \right)}^{+\infty}{\int_{\mathbb{R}}{\frac{f\left( \xi ,\lambda_1 +\phi \left( \xi \right) \right)}{\left< \lambda_1 \right> ^{\rho}}e^{i\left( x\xi +t\phi \left( \xi \right) +t\lambda_1  \right)}d\xi d\lambda_1 }}+\int_{-\infty}^{\phi(\xi)}{\int_{\mathbb{R}}{\frac{f\left( \xi ,\lambda_2-\phi \left( \xi \right) \right)}{\left< \lambda_2  \right> ^{\rho}}e^{i\left( x\xi -t\phi \left( \xi \right) +t\lambda_2  \right)}d\xi d\lambda_2 }}\\
		&=\int_{-\phi \left( \xi \right)}^{+\infty}{U\left( t \right) g_{1,\lambda _1}e^{it\lambda _1}d\lambda _1}+\int_{-\infty}^{\phi \left( \xi \right)}{U\left( -t \right) g_{2,\lambda _2}e^{it\lambda _2}d\lambda _2},
		\end{aligned}
		\end{equation*}
		where $\widehat{g_{1,\lambda_1}}(\xi)=\frac{f\left( \xi ,\lambda_1+\phi\left( \xi \right) \right)}{\left< \lambda_1  \right> ^{\rho}}$, $\widehat{g_{2,\lambda_2}}(\xi)=\frac{f\left( \xi ,\lambda_2-\phi\left( \xi \right) \right)}{\left< \lambda_2  \right> ^{\rho}}$. Therefore, by Minkowski's inequality, estimate \eqref{2.13}, Plancherel's equality and Cauchy-Schwarz inequality, for $\rho>\frac{1}{2}$, we can conclude that,\begin{equation*}
		\begin{aligned}
		\lVert J_xF_{\rho} \rVert _{{L_{x}^{\infty}L_{t}^{2}}}^2\les&\int_{-\phi \left( \xi \right)}^{+\infty}{\lVert J_x U\left( t \right) g_{1,\lambda _1}e^{it\lambda _1} \rVert _{L_{x}^{\infty}L_{t}^{2}}^{2}d\lambda _1}+\int_{-\infty}^{\phi \left( \xi \right)}{\lVert J_x U\left( -t \right) g_{2,\lambda _2}e^{it\lambda _2} \rVert _{L_{x}^{2}L_{t}^{\infty}}^{2}d\lambda _2}\\
		\le&\int_{\mathbb{R}}{\lVert J_xU\left( t \right) g_{1,\lambda _1} \rVert _{L_{x}^{\infty}L_{t}^{2}}^{2}d\lambda _1}+\int_{\mathbb{R}}{\lVert J_x U\left( -t \right) g_{2,\lambda _2}\rVert_{L_{x}^{2}L_{t}^{\infty}}^{2}d\lambda _2}\\
		\les&\int_{\mathbb{R}^2}{\left| \frac{f\left( \xi ,\lambda _1+\phi \left( \xi \right) \right)}{\left< \lambda _1 \right> ^{\rho}} \right|^2d\xi d\lambda _1}+\int_{\mathbb{R}^2}{\left| \frac{f\left( \xi ,\lambda _2-\phi \left( \xi \right) \right)}{\left< \lambda _2 \right> ^{\rho}} \right|^2d\xi d\lambda _2}\\
		\les&\lVert \left< \lambda \right> ^{-\rho} \rVert _{L_{\lambda}^{2}}^{2}\lVert f\left( \xi ,\tau \right) \rVert _{{L_{\xi,\tau}^{2}}}^2\les\lVert f\left( \xi ,\tau \right) \rVert _{{L_{\xi,\tau}^{2}}}^2.
		\end{aligned}
		\end{equation*}
		We point out that the integration in \(t\) is always restricted to the finite interval
		$[-2,2]$, since $\underset{t}{supp}F_{\rho}\subset \left[ -2,2 \right]$. The proofs for \eqref{2.45} and \eqref{2.46} follow by a similar argument, thus, we omit the details. 
	\end{proof}
Recalling the Strichartz estimate \eqref{2.11}, namely $\|U(t)g\|_{L^8_tL^8_x}\les\|g\|_{L^2}$, and combining it with the argument above and interpolation, we obtain the following lemma.
	\begin{lem}\label{lem 2.12}
		For $\rho >\frac{2}{3}\left( 1-\frac{2}{p} \right)$, $2\le p\le8$, one has,
		\be\label{2.47}
		\lVert F_{\rho} \rVert _{L_{x,t}^{p}}\lesssim\lVert f \rVert _{L_{\xi,\tau}^{2}}.
		\ee
		Especially, for any $\rho >\frac{4}{9}$, we have,
		\be\label{2.48}
		\lVert F_{\rho} \rVert _{L_{x,t}^{6}}\lesssim\lVert f \rVert _{L_{\xi,\tau}^{2}}.
		\ee
	\end{lem}
	\begin{proof}
		Recalling the proof of Lemma \ref{lem 2.11} and Strichartz estimate \eqref{2.11}, we may repeat the argument to obtain that, for any $\rho>\frac{1}{2}$, one has,
		\be\label{2.49}\lVert F_{\rho} \rVert _{L_{x,t}^{8}}\lesssim\lVert f \rVert _{L_{\xi,\tau}^{2}}.
		\ee
		By Plancherel’s equality, we have,
		\be\label{2.50}
		\lVert F_0 \rVert _{L_{x,t}^{2}}\sim\lVert f \rVert _{L_{\xi,\tau}^{2}}.
		\ee
		Thus, interpolation between \eqref{2.49} and \eqref{2.50}, with $\frac1p=\frac{1-\theta}{2}+\frac{\theta}{8}$, $\rho>\frac{\theta}{2}$, yields \eqref{2.47}.
	\end{proof}
	In addition, to handle interactions between different frequencies, interpolation of the above estimates \eqref{2.44}, \eqref{2.45}, \eqref{2.46} and \eqref{2.50} is required. We record these interpolated estimates here for later use. We point out that $\theta$ is the weight of the first-listed estimate. Moreover, interpolating the estimate at $\rho>\frac12$ against \eqref{2.50}($\rho=0$) with weight $\theta$ yields the estimate for all $\rho>\frac{\theta}{2}$.
	\begin{lem}(Interpolation between \eqref{2.44} and \eqref{2.45})\label{lem 2.13}
		For any $\rho>\frac12$, $0\le\theta\le1$, and $\underset{t}{supp}F_{\rho}\subset \left[ -2,2 \right]$, one has,
		\be\label{2.51}
		\lVert J_{x}^{\frac{5\theta -1}{4}}F_{\rho} \rVert _{L_{x}^{\frac{4}{1-\theta}}L_{t}^{\frac{2}{\theta}}}\les\lVert f \rVert _{L_{\xi ,\tau}^{2}}.
		\ee
		Let $\theta=\frac{1}{3}$, for $\rho>\frac12$, we have,
		\be\label{2.52}
		\lVert J_{x}^{\frac{1}{6}}F_{\rho} \rVert _{L_{x,t}^{6}}\les\lVert f \rVert _{L_{\xi ,\tau}^{2}}.
		\ee
		In addition, setting $\theta=\frac{4}{5}$, for $\rho>\frac12$, one has,
		\be\label{2.53}
		\lVert J_{x}^{\frac{3}{4}}F_{\rho} \rVert _{L_{x}^{20}L_{t}^{\frac{5}{2}}}\les\lVert f \rVert _{L_{\xi ,\tau}^{2}}.
		\ee
	\end{lem}
\begin{lem}\label{lem 2.14}(Interpolation between \eqref{2.44} and \eqref{2.46})
	For any $\rho>\frac12$, $0\le\theta\le1$, $\delta>0$ and $\underset{t}{supp}F_{\rho}\subset \left[ -2,2 \right]$, one has,
	\be\label{2.54}
	\lVert J_{x}^{s_1}F_{\rho} \rVert _{L_{x}^{p_1}L_{t}^{q_1}}\les\lVert f \rVert _{L_{\xi ,\tau}^{2}},
	\ee
	where $s_1=\theta -\left( 1-\theta \right) \left( \frac{3}{4}+\delta \right)$, $p_1=\frac{2}{1-\theta}$, $q_1=\frac{2}{\theta}$.
\end{lem}
\begin{lem}\label{lem 2.15}(Interpolation between \eqref{2.45} and \eqref{2.46})
	For any $\rho>\frac12$, $0\le\theta\le1$, $\delta>0$ and $\underset{t}{supp}F_{\rho}\subset \left[ -2,2 \right]$, one has,
	\be\label{2.55}
	\lVert J_{x}^{s_2}F_{\rho} \rVert _{L_{x}^{p_2}L_{t}^{q_2}}\les\lVert f \rVert _{L_{\xi ,\tau}^{2}},
	\ee
	where $s_2=-\frac{\theta}{4}-\left( 1-\theta \right) \left( \frac{3}{4}+\delta \right)$, $p_2=\frac{4}{2-\theta}$, $q_2=\infty$. 
\end{lem}
\begin{lem}\label{lem 2.16}(Interpolation between \eqref{2.54} and \eqref{2.50})
	For any $0\le\theta_1\le1$, $0\le\theta_2\le1$, $\delta>0$, $\rho>\frac{\theta_2}{2}$ and $\underset{t}{supp}F_{\rho}\subset \left[ -2,2 \right]$, one has,
	\be\label{2.56}
	\lVert J_{x}^{s_3}F_{\rho} \rVert _{L_{x}^{p_3}L_{t}^{q_3}}\les\lVert f \rVert _{L_{\xi ,\tau}^{2}},
	\ee
	where $s_3=\theta_2\left[\theta_1 -\left( 1-\theta_1 \right) \left( \frac{3}{4}+\delta \right)\right]$, $p_3=\frac{2}{1-\theta_1\theta_2}$, $q_3=\frac{2}{1-(1-\theta_1)\theta_2}$.
\end{lem}
\begin{lem}\label{lem 2.17}(Interpolation between \eqref{2.55} and \eqref{2.50})
	For any $0\le\theta_1\le1$, $0\le\theta_2\le1$, $\delta>0$, $\rho>\frac{\theta_2}{2}$ and $\underset{t}{supp}F_{\rho}\subset \left[ -2,2 \right]$, one has,
	\be\label{2.57}
	\lVert J_{x}^{s_4}F_{\rho} \rVert _{L_{x}^{p_4}L_{t}^{q_4}}\les\lVert f \rVert _{L_{\xi ,\tau}^{2}},
	\ee
	where $s_4=-\theta_2\left[\frac{\theta _1}{4}+\left( 1-\theta _1 \right) \left( \frac{3}{4}+\delta \right) \right]$, $p_4=\frac{4}{2-\theta_1\theta_2}$, $q_4=\frac{2}{1-\theta_2}$. Setting $\theta_1=\frac23$ and $\theta_2=\frac35$, we obtain
	\be\label{2.58}
	\lVert J_{x}^{-s}F_{\rho} \rVert _{L_{x}^{\frac52}L_{t}^{5}}\les\lVert f \rVert _{L_{\xi ,\tau}^{2}},
	\ee
	holds for any $\rho>\frac{3}{10}$, $s>\frac14$.
\end{lem}
Finally, we record an $L_t^qL_x^p$-type estimate for later use. This estimate follows from \eqref{2.8} with $p=2$, $q=\infty$ together with the argument used in the proof of \eqref{lem 2.11}.
\begin{lem}
	For any $\rho>\frac12$, we have,
	\be\label{2.59}
	\lVert F_{\rho} \rVert _{L_{t}^{\infty}L_{x}^{2}}\les\lVert f \rVert _{L_{\tau ,\xi}^{2}}.
	\ee
\end{lem}
    \section{Proof of trilinear estimate, Theorem \ref{thm 1.3}, \ref{thm 1.6}}\label{section 3}
    \hspace{1em}
    In this section, we prove the key trilinear estimate. First, following the idea of Tao\cite{tao2001multilinear}, we write Theorem \ref{thm 1.3}, \ref{thm 1.6} in the form of an integral over ``hyperplane", $A_k$, which is defined as follows.
    \begin{equation*}
    A_k\left( \mathbb{R}^2 \right) :=\left\{ \left( \vec{\xi}, \vec{\tau} \right) :\sum_{j=1}^k{\xi _j}=\sum_{j=1}^k{\tau _j}=0 \right\} ,
    \end{equation*}
    with $\vec{\xi }=\left( \xi _1,...,\xi _k \right)$, $\vec{\tau }=\left( \tau _1,...,\tau _k \right)$, $k\in\mathbb{N}$, $k\ge3$. By duality and Plancherel’s equality, one has,
    \be\label{3.1}
    \begin{aligned}
    LHS\ of\ \eqref{1.12}=&\underset{\lVert v \rVert_{X^{-s,1-\sigma}}=1}{sup}\int_{\mathbb{R}^2}{\left( \frac{\xi ^2\widehat{u_1u_2u_3}}{\phi^* \left( \xi \right)} \right) ^{\lor}\overline{v}dxdt}\\
    =&\underset{\lVert v \rVert _{X^{-s,1-\sigma}}=1}{sup}\int_{A_4}{\widehat{u_1}\left( \xi _1,\tau _1 \right) \widehat{u_2}\left( \xi _2,\tau _2 \right) \widehat{u_3}\left( \xi _3,\tau _3 \right) \frac{{\xi _4}^2\widehat{\overline{v}}\left( \xi _4,\tau _4 \right)}{\phi^* \left( \xi _4 \right)}}.
\end{aligned}
\ee
Recall that $\phi \left( \xi \right) =\left| \xi \right|^3-\frac{1}{2}\left| \xi \right|$ and $\lVert u \rVert _{X^{s,b}}\sim\lVert \left< \xi \right> ^s\left< \left| \tau \right|-\phi \left( \xi \right) \right> ^b\widehat{u} \rVert _{L_{\xi ,\tau}^{2}}$, for simplicity, let us denote,
\be\label{3.2}
\begin{aligned}
&L_j\left( \xi _j,\tau _j \right) :=\left| \tau _j \right|-\phi \left( \xi _j \right),\ j=1,2,3,4,\\
&f_j\left( \xi _j,\tau _j \right) :=\left< \xi _j \right> ^s\left< L_j \right> ^b\widehat{u_j}\left( \xi _j,\tau _j \right) ,\ j=1,2,3,\quad f_4\left( \xi _4,\tau _4 \right) :=\left< \xi _4 \right> ^{-s}\left< L_4 \right> ^{1-\sigma}\widehat{\overline{v}}\left( \xi _4,\tau _4 \right).
\end{aligned}\ee
Then, with the notations above, we have,
\be\label{3.3} 
RHS\ of\ \eqref{1.12}\sim\prod_{j=1}^3{\lVert f_j \rVert _{L_{\xi ,\tau}^{2}}}.
\ee
Thus, to prove \eqref{1.12}, it suffices to prove,
\begin{equation}\label{3.4}
\Gamma:=\left| \int_{A_4}{\frac{\left| \xi _4 \right|\left< \xi _1 \right> ^{-s}\left< \xi _2 \right> ^{-s}\left< \xi _3 \right> ^{-s}\prod_{j=1}^4{f_j\left( \xi _j,\tau _j \right)}}{\left< \xi _4 \right> ^{-s+2}\left< L_1 \right> ^b\left< L_2 \right> ^b\left< L_3 \right> ^b\left< L_4 \right> ^{1-\sigma}}} \right|\lesssim\prod_{j=1}^4{\lVert f_j \rVert _{L_{\xi}^{2}L_{\tau}^{2}}},
\end{equation}
where we used $| \phi ^{*} | \sim |\xi|\left< \xi \right> ^2$ and $f_j$ are some $L^2$ functions. By the symmetry among $\xi_1,\xi_2,\xi_3$, we may assume that $|\xi_1|\le|\xi_2|\le|\xi_3|$. In order to establish the estimate \eqref{3.4}, we split the hyperplane into the following regions according to the frequency interactions.\begin{itemize}
	\item \textbf{Case \uppercase\expandafter{A}.}(\textbf{Low-Low-Low-interaction})\ $\left| \xi _3 \right|\le10,$
	\item \textbf{Case \uppercase\expandafter{B}.}(\textbf{High-Low-Low-interaction})\ $\left| \xi _3 \right|\ge 10$, $\left| \xi _2 \right|\le 4,$ 
	\item \textbf{Case \uppercase\expandafter{C}.}(\textbf{High-High-Low-interaction})\ $\left| \xi _3 \right|\ge 10,\ \left| \xi _2 \right|\ge 4,\ \left| \xi _1 \right|\le 1,$
	\item \textbf{Case \uppercase\expandafter{D}.}(\textbf{High-High-High$\boldsymbol{\times}$High-interaction})\ $\left| \xi _3 \right|\ge 10,\ \left| \xi _2 \right|\ge4,\ \left| \xi _1 \right|\ge 1$, $\left| \xi _4 \right|\ge\frac{\left| \xi _1 \right|}{4},$
		\item \textbf{Case \uppercase\expandafter{E}.}(\textbf{High-High-High$\boldsymbol{\times}$Low-interaction})\ $\left| \xi _3 \right|\ge 10,\ \left| \xi _2 \right|\ge4,\ \left| \xi _1 \right|\ge 1$, $\left| \xi _4 \right|\le\frac{\left| \xi _1 \right|}{4}.$
\end{itemize}
In some cases, we further consider the following four subcases.
 $$\textbf{(a)}\ | L_1 | =MAX,\quad  \textbf{(b)}\ | L_2 | =MAX,\quad \textbf{(c)}\ | L_3 | =MAX,\quad \textbf{(d)}\ | L_4 | =MAX,$$
 with $MAX:=\underset{j=1,2,3,4}{\max}| L_j | $. These subcases further determine the modulation interactions. For notational simplicity, we write the multiplier in \eqref{3.4} as,
\begin{equation*}
M:=\frac{\left< \xi _1 \right> ^{-s}\left< \xi _2 \right> ^{-s}\left< \xi _3 \right> ^{-s}\left| \xi _4 \right|}{\left< \xi _4 \right> ^{-s+2}}.
\end{equation*}
Moreover, as mentioned before, we will establish \eqref{3.4} in two distinct regions, each with its own requirement on the Sobolev index $s$. We first illustrate the obstruction encountered when using only the Strichartz estimates. The obstruction to lowering $s$ comes from the ``bad'' region, which is defined as follows.
\be\label{3.5}
\varOmega :=\left\{ \left( \vec{\xi},\vec{\tau} \right) \in A_4|\left( \vec{\xi},\vec{\tau} \right) lies\ in\ Case\ E\ and\ subcase\ \left( d \right) \right\} ,
\ee
while the other one is $A_4\setminus\varOmega$.  Then, one has the following propositions.
\begin{pro}\label{pro 3.1}
	In $A_4\setminus\varOmega$, given any $s>-\frac34$, there exists a $\sigma_1=\sigma_1(s):=\min \left\{ \frac{7}{10},\frac54+s \right\}>\frac12$ such that for any $\sigma$ satisfying $\frac12<\sigma<\sigma_1$, \eqref{3.4} holds.
\end{pro}
\begin{pro}\label{pro 3.2}(\textbf{Using only the Strichartz estimates})
	In $\varOmega$, given any $s>-\frac23$, there exists a $\sigma_2=\sigma_2(s)>\frac12$ such that for any $\sigma$ satisfying $\frac12<\sigma<\sigma_2:=\frac76+s$, \eqref{3.4} holds.
\end{pro}
By applying a refined $\left[ k;Z \right]$-multiplier norm method, we strengthen Proposition \eqref{pro 3.2}.
\begin{pro}\label{pro 3.3}(\textbf{Applying $\left[ k;Z \right]$-multiplier norm method})
	In $\varOmega$, given any $s>-\frac34$, there exists a $\sigma_3=\sigma_3(s)>\frac12$ such that for any $\sigma$ satisfying $\frac12<\sigma<\sigma_3:=\frac54+s$, \eqref{3.4} holds.
\end{pro}
Then, choosing $\sigma_0=min\{\sigma_1,\sigma_3\}=min\{\sigma_1,\sigma_2\}$, Theorem \ref{thm 1.3} follows by Proposition \ref{pro 3.1} and \ref{pro 3.2}, Theorem \ref{thm 1.6} follows by Proposition \ref{pro 3.1} and \ref{pro 3.3}. We begin by proving Proposition \ref{pro 3.1}.
    \subsection{Proof of Proposition \ref{pro 3.1}}
    \begin{proof}
    	We consider \eqref{3.4} in the region $A_4\setminus\varOmega$. Noting that $\left< \xi _4 \right> \le 1+3\left| \xi _3 \right|\les\left< \xi _3 \right>$, then, for any $s<s_0$, one has,
    	\be\label{3.6}
    	\frac{\left< \xi _4 \right> ^{s_0}}{\prod_{j=1}^3{\left< \xi _j \right> ^{s_0}}}=\left( \frac{\left< \xi _4 \right>}{\prod_{j=1}^3{\left< \xi _j \right>}} \right) ^s\left( \frac{\left< \xi _4 \right>}{\prod_{j=1}^3{\left< \xi _j \right>}} \right) ^{s_0-s}\les\left( \frac{\left< \xi _4 \right>}{\prod_{j=1}^3{\left< \xi _j \right>}} \right) ^s.
    	\ee
    	Thus, to prove \eqref{3.4} for $s>-\frac34$, it suffices to consider $s$ close to $-\frac34$. Therefore, we set $s=-\frac34+\epsilon$, where $\epsilon$ is a small positive constant. Let us first consider \textbf{Case A}.
    	\begin{itemize}
    		\item \textbf{Case \uppercase\expandafter{A}.}(\textbf{Low-Low-Low-interaction})\ $\left| \xi _3 \right|\le 10.$\ It follows that $\left| \xi _1 \right|$, $\left| \xi _2 \right|\lesssim1$, thus, for $s<0$, one has $M\les\frac{\prod_{j=1}^3{\left< \xi _j \right> ^{-s}}}{\left< \xi _4 \right> ^{-s+1}}\lesssim1$ and $\frac{1}{\left< L_4 \right> ^{1-\sigma}}\les1$. Hence, by Plancherel’s equality, Hölder's inequality, \eqref{2.48} and \eqref{2.50}, the integral in this domain is bounded by,
    		\begin{equation*}
    		\begin{aligned}
    		\varGamma _A\lesssim&\int_{A_4}{\left| \frac{f_1\left( \xi _1,\tau _1 \right)}{\left< L_1 \right> ^b}\frac{f_2\left( \xi _2,\tau _2 \right)}{\left< L_2 \right> ^b}\frac{f_3\left( \xi _3,\tau _3 \right)}{\left< L_3 \right> ^b}f_4\left( \xi _4,\tau _4 \right) \right|}\\
    		=&\int_{\mathbb{R}^2}{\prod_{j=1}^3{F_{b}^{\left( j \right)}}{F_{0}^{\left( 4 \right)}}dxdt}\le\lVert F_{0}^{(4)} \rVert _{L_{x}^{2}L_{t}^{2}}\prod_{j=1}^3{\lVert F_{b}^{(j)} \rVert _{L_{x}^{6}L_{t}^{6}}}\lesssim\prod_{j=1}^4{\lVert f_j \rVert _{L_{\xi}^{2}L_{\tau}^{2}}},
    		\end{aligned}
    		\end{equation*}
    		provided that $b>\frac12>\frac49$, where we used the notation $\widehat{F_{\rho}^{\left( j \right)}}:=\frac{f_j\left( \xi _j,\tau _j \right)}{\left< L_j \right> ^{\rho}}$ for $j=1,2,3,4$ and $\varGamma _A$ denotes the integral in the domain $A$.
    		\item \textbf{Case \uppercase\expandafter{B}.}(\textbf{High-Low-Low-interaction})\ $\left| \xi _3 \right|\ge10$, $\left| \xi _2 \right|\le 4.$\ It follows that $\left| \xi _4 \right|\ge \left| \xi _3 \right|-\left| \xi _2 \right|-\left| \xi _1 \right|\ge \left| \xi _3 \right|-\frac{4}{10}\left| \xi _3 \right|-\frac{4}{10}\left| \xi _3 \right|\gtrsim\left| \xi _3 \right|$ and $M\les\frac{\left< \xi _3 \right> ^{-s}}{\left< \xi _4 \right> ^{-s+1}}\les1$. The estimate then follows by the similar argument used in \textbf{Case A}.
    		\item \textbf{Case \uppercase\expandafter{C}.}(\textbf{High-High-Low-interaction})\ $\left| \xi _3 \right|\ge10$, $\left| \xi _2 \right|\ge 4$, $\left| \xi _1 \right|\le 1.$\ It follows that $M\les\frac{\left< \xi _2 \right> ^{-s}\left< \xi _3 \right> ^{-s}}{\left< \xi _4 \right> ^{-s+1}}\le \frac{\left< \xi _2 \right> ^{\frac{3}{4}}\left< \xi _3 \right> ^{\frac{3}{4}}}{\left< \xi _4 \right> ^{\frac{7}{4}-\epsilon }}$. Then, by Plancherel’s equality, Hölder's inequality, \eqref{2.43}, \eqref{2.53} and \eqref{2.58},  one has,
    		\begin{equation*}
    		\begin{aligned}
    		\varGamma _C\lesssim&\int_{A_4}{\left| \frac{\chi _{\left| \xi _1 \right|\le 1}f_1\left( \xi _1,\tau _1 \right)}{\left< L_1 \right> ^b}\frac{\left< \xi _2 \right>^{\frac{3}{4}}f_2\left( \xi _2,\tau _2 \right)}{\left< L_2 \right> ^b}\frac{\left< \xi _3 \right>^{\frac{3}{4}}f_3\left( \xi _3,\tau _3 \right)}{\left< L_3 \right> ^b}\frac{f_4\left( \xi _4,\tau _4 \right)}{\left< \xi _4 \right> ^{\frac{7}{4}-\epsilon _1}\left< L_4 \right> ^{1-\sigma}} \right|}\\
    		\le&\lVert P_1F_{b}^{\left( 1 \right)} \rVert _{L_{x}^{2}L_{t}^{\infty}}\lVert J_{x}^{\frac{3}{4}}F_{b}^{\left( 2 \right)} \rVert _{L_{x}^{20}L_{t}^{\frac{5}{2}}}\lVert J_{x}^{\frac{3}{4}}F_{b}^{\left( 3 \right)} \rVert _{L_{x}^{20}L_{t}^{\frac{5}{2}}}\lVert J_{x}^{-\left( \frac{7}{4}-\epsilon \right)}F_{1-\sigma}^{\left( 4 \right)} \rVert _{L_{x}^{\frac{5}{2}}L_{t}^{5}}\lesssim\prod_{j=1}^4{\lVert f_j \rVert _{L_{\xi}^{2}L_{\tau}^{2}}},
    		\end{aligned}
    		\end{equation*}
    		provided that,
    	    \be\label{3.7}
    	    1-\sigma >\frac{3}{10},\quad b>\frac{1}{2},\quad \frac74-\epsilon>\frac14.
    	    \ee
    		\item \textbf{Case \uppercase\expandafter{D}.}(\textbf{High-High-High$\boldsymbol{\times}$High-interaction})\ $\left| \xi _3 \right|\ge10,\left| \xi _2 \right|\ge4,\left| \xi _1 \right|\ge1$, $\left| \xi _4 \right|\ge\frac{\left| \xi _1 \right|}{4}.$\ It follows that $M\les\frac{\left< \xi _1 \right> ^{-s}\left< \xi _2 \right> ^{-s}\left< \xi _3 \right> ^{-s}}{\left< \xi _4 \right> ^{-s+1}}\les\frac{\left< \xi _2 \right> ^{-s}\left< \xi _3 \right> ^{-s}}{\left< \xi _4 \right>}\les\frac{\left< \xi _2\xi _3 \right>^{-s}}{\left< \xi _1 \right> ^{\frac{3}{4}+\epsilon_1}\left< \xi _4 \right> ^{\frac{1}{4}-\epsilon_1}}$, where $\epsilon_1$ is a small positive constant to be determined. Recalling \eqref{2.56} that for any $0\le\theta_1,\theta_2\le1$, $\delta>0$, $\rho>\frac{\theta_2}{2}$, $\underset{t}{supp}F_{\rho}\subset \left\{ t|\left| t \right|\le2 \right\}$, one has,
    		\be\label{3.8}
    		\lVert J_{x}^{s_3}F_{\rho} \rVert _{L_{x}^{p_3}L_{t}^{q_3}}\les\lVert f \rVert _{L_{\xi ,\tau}^{2}},
    		\ee
    			where $s_3=\theta_2\left[\theta_1 -\left( 1-\theta_1 \right) \left( \frac{3}{4}+\delta \right)\right]$, $p_3=\frac{2}{1-\theta_1\theta_2}$, $q_3=\frac{2}{1-(1-\theta_1)\theta_2}$. Setting $\theta _1=\frac{4+4s}{1-4s}=\frac{1+4\epsilon }{4-4\epsilon },\theta _2=\frac{1-4s}{5}=\frac{4-4\epsilon }{5}$, we have,
    		\be\label{3.9}
    		\lVert J_{x}^{-\frac{1}{4}+\epsilon _2}F_{\rho} \rVert _{L_{x}^{\frac{10}{1-4s}}L_{t}^{\frac{5}{4+4s}}}\les\lVert f \rVert _{L_{\xi ,\tau}^{2}},
    		\ee
    		where $\epsilon_2=\frac{1}{5}\left( 10\epsilon -3\delta +8\epsilon \delta \right)$. Now we choose $\delta$ satisfying $\delta<\frac{10\epsilon}{3-8\epsilon}$ so that $\epsilon_2>0$, and choose $\epsilon_1<\epsilon_2$. Then, we have $M\les\frac{\left< \xi _2 \right> ^{-s}\left< \xi _3 \right> ^{-s}}{\left< \xi _1 \right> ^{\frac{3}{4}+\epsilon _1}\left< \xi _4 \right> ^{\frac{1}{4}-\epsilon _1}}\les\frac{\left< \xi _2 \right> ^{-s}\left< \xi _3 \right> ^{-s}}{\left< \xi _1 \right> ^{\frac{3}{4}+\epsilon _1}\left< \xi _4 \right> ^{\frac{1}{4}-\epsilon_2}}$.
    		Moreover, setting $\theta=\frac{1-4s}{5}$ in \eqref{2.51}, we have,
    		\be\label{3.10}
    		\lVert J_{x}^{-s}F_{\rho} \rVert _{L_{x}^{\frac{5}{1+s}}L_{t}^{\frac{10}{1-4s}}}\les\lVert f \rVert _{L_{\xi ,\tau}^{2}},
    		\ee
    		where $\rho>\frac12$, $\underset{t}{supp}F_{\rho}\subset \left\{ t|\left| t \right|\le2 \right\}$. Therefore, by Plancherel’s equality, Hölder's inequality, estimates \eqref{2.46}, \eqref{3.9} and \eqref{3.10}, one has,
    		\begin{equation*}
    		\begin{aligned}
    		\varGamma _D\lesssim&\int_{A_4}{\left| \frac{f_1\left( \xi _1,\tau _1 \right)}{\left< \xi _1 \right> ^{\frac{3}{4}+\epsilon _1}\left< L_1 \right> ^b}\frac{\left< \xi _2 \right>^{-s}f_2\left( \xi _2,\tau _2 \right)}{\left< L_2 \right> ^b}\frac{\left< \xi _3 \right>^{-s}f_3\left( \xi _3,\tau _3 \right)}{\left< L_3 \right> ^b}\frac{f_4\left( \xi _4,\tau _4 \right)}{\left< \xi _4 \right> ^{\frac{1}{4}-\epsilon _2}\left< L_4 \right> ^{1-\sigma}} \right|}\\
    		\lesssim&\lVert J_{x}^{-\left( \frac{3}{4}+\epsilon _1 \right)}F_{b}^{\left( 1 \right)} \rVert _{L_{x}^{2}L_{t}^{\infty}}\lVert J_{x}^{-s}F_{b}^{\left( 2 \right)} \rVert _{L_{x}^{\frac{5}{1+s}}L_{t}^{\frac{10}{1-4s}}}\lVert J_{x}^{-s}F_{b}^{\left( 3 \right)} \rVert _{L_{x}^{\frac{5}{1+s}}L_{t}^{\frac{10}{1-4s}}}\lVert J_{x}^{-\frac{1}{4}+\epsilon _2}F_{1-\sigma}^{\left( 4 \right)} \rVert _{L_{x}^{\frac{10}{1-4s}}L_{t}^{\frac{5}{4+4s}}}\\
    		\lesssim&\prod_{j=1}^4{\lVert f_j \rVert _{L_{\xi}^{2}L_{\tau}^{2}}},
    		\end{aligned}
    		\end{equation*}
    		provided that,
    		\be\label{3.11}
    		1-\sigma>\frac{1-4s}{10}, \quad b>\frac12.
    		\ee
    		\item \textbf{Case \uppercase\expandafter{E}.}(\textbf{High-High-High$\boldsymbol{\times}$Low-interaction})\ $\left| \xi _3 \right|\ge10,\left| \xi _2 \right|\ge4,\left| \xi _1 \right|\ge1$, $\left| \xi _4 \right|\le\frac{|\xi_1|}{4}.$\ To estimate the integral in this case, we will take advantage of the resonance function $H$, which is defined as follows. Recalling that $L_j=\operatorname{sgn}(\tau_j)\tau_j-\phi(\xi_j)$, we denote,
    		\be\label{3.12}
    		H:=\sum_{j=1}^4{\operatorname{sgn}(\tau_j) L_j}=-\sum_{j=1}^4{\operatorname{sgn}(\tau_j) \phi \left( \xi _j \right)}.
    		\ee
    		In addition, since $|\xi_1|\le|\xi_2|\le|\xi_3|$ and $|\xi_4|\le\frac{|\xi_1|}{4}$, one has,
    		\be\label{3.13} 
    		\left| \xi _3 \right|=\left| \xi _2 \right|+\left| \xi _1 \right|\pm\left| \xi _4 \right|\ge|\xi_2|+\frac34|\xi_1|.
    		\ee
    		Moreover, it can be checked that $|\xi_2|\ge|\xi_3|-|\xi_1|-|\xi_4|\ge|\xi_3|-\frac54|\xi_2|$, which will lead to,
    		\be\label{3.14}
    		|\xi_2|\ge\frac49|\xi_3|,
    		\ee
    		\be\label{3.15}
    		\left| \xi _1 \right|+\left| \xi _2 \right|+\left| \xi _3 \right|+\left| \xi _4 \right|\le\frac54|\xi_1|+|\xi_2|+\frac94|\xi_2|\le\frac92|\xi_2|\le\frac92|\xi_2|{|\xi_1|}^2.
    		\ee
    		Now we claim that,
    		\begin{lem}\label{lem 3.3}
    			Under the condition of \textbf{Case E}, one has,
    			\be\label{3.16}
    			|H|\ge\frac{25}{72}|\xi_1\xi_2\xi_3|.
    			\ee
    		\end{lem}
    	\textbf{Proof of Lemma 3.3}\ By \eqref{3.13}, \eqref{3.14}, and \eqref{3.15}, we can obtain,
    	\begin{equation*}
    	\begin{aligned}
    	\left| H \right|&\ge \left| \xi _3 \right|^3-\left| \xi _2 \right|^3-\left| \xi _1 \right|^3-\left| \xi _4 \right|^3-\frac{1}{2}\left( \left| \xi _1 \right|+\left| \xi _2 \right|+\left| \xi _3 \right|+\left| \xi _4 \right| \right)\\
    	&\ge \left| \xi _2 \right|^3+\frac{27}{64}\left| \xi _1 \right|^3+\frac94\left| \xi _2 \right|^2|\xi_1|+\frac{27}{16}|\xi_2|\left| \xi _1 \right|^2-\left| \xi _2 \right|^3-\left| \xi _1 \right|^3-\left| \xi _4 \right|^3-\frac94|\xi_2|{|\xi_1|}^2\\
    	&\ge\frac{9}{4}|\xi_2|^2\left| \xi _1 \right|-\frac{9}{16}|\xi_2|\left| \xi _1 \right|^2-\frac{37}{64}\left| \xi _1 \right|^3-\frac{1}{64}\left| \xi _1 \right|^3\ge\frac{35}{32}|\xi_2|^2\left| \xi _1 \right|\ge\frac{25}{72}|\xi_1\xi_2\xi_3|.
    	\end{aligned}
    	\end{equation*}
    	Next, we will proceed the estimate under subcases \textbf{(a)}, \textbf{(b)}, and \textbf{(c)}.
    	\subitem \textbf{Subcase \uppercase\expandafter{E}.(a)} $| L_1 |=MAX:=\underset{j=1,2,3,4}{\max}| L_j |$.\ On the one hand, by \eqref{3.12}, one can observe that $\left| H \right|\le \sum_{j=1}^4{\left| L_j \right|}\les MAX=\left| L_1 \right|$. By \eqref{3.16}, it leads to $|L_1|\gtrsim|\xi_1\xi_2\xi_3|$. On the other hand, we can perform the modulation exponent transfer technique as follows.
    	\be\label{3.17}
    	\left< L_1 \right> ^b\left< L_2 \right> ^b\left< L_3 \right> ^b\left< L_4 \right> ^{1-\sigma}\ge\left< L_1 \right> ^{1-\sigma}\left< L_2 \right> ^b\left< L_3 \right> ^b\left< L_4 \right> ^b.
    	\ee
    	Thus, since $-s+1\ge\frac14$, combining $|L_1|\gtrsim|\xi_1\xi_2\xi_3|$ and \eqref{3.17} yields,
    	\be\label{3.18}
    	\frac{M}{\left< L_1 \right> ^{1-\sigma}}\les\frac{\left| \xi _1\xi _2\xi _3 \right|^{-s}}{\left< \xi _4 \right> ^{-s+1}\left| L_1 \right|^{1-\sigma}}\les\frac{\left| \xi _1\xi _2\xi _3 \right|^{-s+\sigma -1}}{\left< \xi _4 \right>^{\frac{1}{4}}}\les\frac{\left| \xi _1\xi _2\xi _3 \right|^{\frac{1}{4}}}{\left< \xi _4 \right>^{\frac{1}{4}}}\les\frac{\left< \xi _3 \right>}{\left< \xi _2\right>^{\frac14}\left<\xi _4 \right>^{\frac{1}{4}}},
    	\ee
    	under the condition that,
    	\be\label{3.19}
    	-s+\sigma-1\le\frac14.
    	\ee 
    	Therefore, by Plancherel’s equality, Hölder's inequality, estimates \eqref{2.44}, \eqref{2.45} and \eqref{2.50}, one has,
    	\begin{equation*}
    	\begin{aligned}
    	\varGamma _{E\cap(a)}\lesssim&\int_{A_4}{\left| f_1\left( \xi _1,\tau _1 \right) \frac{f_2\left( \xi _2,\tau _2 \right)}{\left< \xi _2 \right>^{\frac{1}{4}}\left< L_2 \right> ^b}\frac{\left< \xi _3 \right>f_3\left( \xi _3,\tau _3 \right)}{\left< L_3 \right> ^b}\frac{f_4\left( \xi _4,\tau _4 \right)}{\left< \xi _4 \right> ^{\frac{1}{4}}\left< L_4 \right> ^b} \right|}\\
    	\lesssim&\lVert F_{0}^{\left( 1 \right)} \rVert _{L_{x,t}^{2}}\lVert J_{x}^{-\frac{1}{4}}F_{b}^{\left( 2 \right)} \rVert _{L_{x}^{4}L_{t}^{\infty}}\lVert J_xF_{b}^{\left( 3 \right)} \rVert _{L_{x}^{\infty}L_{t}^{2}}\lVert J_{x}^{-\frac{1}{4}}F_{b}^{\left( 4 \right)} \rVert _{L_{x}^{4}L_{t}^{\infty}}\lesssim\prod_{j=1}^4{\lVert f_j \rVert _{L_{\xi}^{2}L_{\tau}^{2}}},
    	\end{aligned}
    	\end{equation*}
    	as long as \eqref{3.19} and $b>\frac12$ hold.
    	\subitem \textbf{Subcase \uppercase\expandafter{E}.(b)} $| L_2 |=MAX$.\ In this subcase, it follows that,
    	\be\label{3.20}
    	\left< L_1 \right> ^b\left< L_2 \right> ^b\left< L_3 \right> ^b\left< L_4 \right> ^{1-\sigma}\ge\left< L_1 \right> ^b\left< L_2 \right> ^{1-\sigma}\left< L_3 \right> ^b\left< L_4 \right> ^b,\quad \frac{M}{\left< L_2 \right> ^{1-\sigma}}\les\frac{\left| \xi _3 \right|}{\left< \xi _1\right>^{\frac14}\left<\xi _4 \right>^{\frac{1}{4}}}.
    	\ee
    	Then, the integral can be estimated similarly to \textbf{Subcase \uppercase\expandafter{E}.(a)} if \eqref{3.19} and $b>\frac12$ hold.
    	\subitem \textbf{Subcase \uppercase\expandafter{E}.(c)} $| L_3 |=MAX$.\ In this subcase, noticed that $\left| \xi _2 \right|\sim\left| \xi _3 \right|$, one has,
    	\be\label{3.21}
    	\left< L_1 \right> ^b\left< L_2 \right> ^b\left< L_3 \right> ^b\left< L_4 \right> ^{1-\sigma}\ge\left< L_1 \right> ^b\left< L_2 \right> ^b\left< L_3 \right> ^{1-\sigma}\left< L_4 \right> ^b,\quad \frac{M}{\left< L_3 \right> ^{1-\sigma}}\les\frac{\left| \xi _2 \right|}{\left< \xi _1\right>^{\frac{1}{4}}\left<\xi _4 \right>^{\frac{1}{4}}}.
    	\ee
    	Hence, it can be handled similarly to \textbf{Subcase \uppercase\expandafter{E}.(a)} whenever \eqref{3.19} and $b>\frac12$ hold.\end{itemize}
    	Finally, to close the proof, we summarize the restrictions on the parameters. Collecting conditions \eqref{3.7} and \eqref{3.19}, we conclude that \eqref{3.4} holds for any $\sigma$ satisfying,
    	\be\label{3.22}
    	\frac12<\sigma<\sigma _1:=\min \left\{ \frac{7}{10},\frac54+s \right\}.
    	\ee
    	The proof is now complete.\end{proof}
    \subsection{Proof of Proposition \ref{pro 3.2}}
    \begin{proof}
    Next, we turn to consider the problematic region $\varOmega$. More precisely, we will proceed the estimate under the following condition.
    \be\label{3.23}
    \textbf{Subcase E.(d)}\ \left| \xi _3 \right|\ge 10,\ \left| \xi _2 \right|\ge4,\ \left| \xi _1 \right|\ge 1,\ \left| \xi _4 \right|\le\frac{\left| \xi _1 \right|}{4},\ |L_4|=MAX=\underset{j=1,2,3,4}{\max}| L_j |.
    \ee
    This corresponds to the $High-High-High\times Low$-frequency interaction, and the modulation in the $Low-Low-Low\times High$-interaction. As in the previous proof, due to \eqref{3.6}, we consider only the case where $s$ is close to $-\frac23$ from above. Using \eqref{3.23} and recalling that $|L_4|=MAX\gtrsim|\xi_1\xi_2\xi_3|$, one has,
    \be\label{3.24}
    M\les\frac{|\xi_1\xi_2\xi_3|^{-s}}{\left< \xi _4 \right> ^{-s+1}}\les|\xi_1\xi_2\xi_3|^{-s},\ \frac{M}{\left< L_4 \right> ^{1-\sigma}}\les\left| \xi _1\xi _2\xi _3 \right|^{-s+\sigma -1}\les\left| \xi _1\xi _2\xi _3 \right|^{\frac16}\sim\left< \xi _1 \right> ^{\frac{1}{6}}\left< \xi _2 \right> ^{\frac{1}{6}}\left< \xi _3 \right> ^{\frac{1}{6}},
    \ee
    provided that,
    \be\label{3.25}
    -s+\sigma-1\le\frac16.
    \ee
    Thus, by Plancherel’s equality, Hölder's inequality, estimates \eqref{2.50} and \eqref{2.52}, one has,
    \begin{equation*}
    \begin{aligned}
    \varGamma _{E\cap(d)}\lesssim&\int_{A_4}{\left| \frac{\left< \xi _1 \right>^{\frac{1}{6}}f_1\left( \xi _1,\tau _1 \right)}{\left< L_1 \right> ^b}\frac{\left< \xi _2 \right>^{\frac{1}{6}}f_2\left( \xi _2,\tau _2 \right)}{\left< L_2 \right> ^b}\frac{\left< \xi _3 \right>^{\frac{1}{6}}f_3\left( \xi _3,\tau _3 \right)}{\left< L_3 \right> ^b}f_4\left( \xi _4,\tau _4 \right) \right|}\\
    \lesssim&\lVert J_{x}^{\frac{1}{6}}F_{b}^{\left( 1 \right)} \rVert _{L_{x,t}^{6}}\lVert J_{x}^{\frac{1}{6}}F_{b}^{\left( 2 \right)} \rVert _{L_{x,t}^{6}}\lVert J_{x}^{\frac{1}{6}}F_{b}^{\left( 3 \right)} \rVert _{L_{x,t}^{6}}\lVert F_{0}^{\left( 4 \right)} \rVert _{L_{x,t}^{2}}\lesssim\prod_{j=1}^4{\lVert f_j \rVert _{L_{\xi}^{2}L_{\tau}^{2}}},
    \end{aligned}
    \end{equation*}
    if \eqref{3.25} and $b>\frac12$ hold. Therefore, in this region, \eqref{3.4} holds for any $\sigma$ satisfying,
    \be\label{3.26}
    \frac12<\sigma<\sigma_2:=\frac76+s.
    \ee 
    This completes the proof.\end{proof}
\begin{rem}
	One can observe that here we cannot establish the estimate to the range $s\le-\frac23$, due to
	$\langle L_4\rangle^{1-\sigma}\gtrsim |\xi_1\xi_2\xi_3|^{1-\sigma}$
	and $|\xi_4|\ll|\xi_1|$. A similar situation occurs in Kenig's study of the KdV equation \cite{kenig1993cauchy}.
\end{rem}
 \subsection{Proof of Proposition \ref{pro 3.3}}
\begin{proof}
	To prove Proposition \ref{pro 3.3}, we first introduce the $\left[ k;Z \right]$-multiplier norm defined in\cite{tao2001multilinear}. In applications, $Z$ is usually taken to be $\mathbb{R}^{d+1}$ or $\mathbb{Z}^d\times \mathbb{R}$, here we use $Z=\mathbb{R}^{2}$. Let $A_k$ be the ``hyperplane" defined at the beginning of Section \ref{section 3}. Then a $\left[ k;\mathbb{R}^2 \right]$-multiplier is a function: $\mathcal{M}:A_k\left( \mathbb{R}^2 \right) \rightarrow \mathbb{C}$ whose norm $\lVert \mathcal{M} \rVert _{\left[ k;\mathbb{R}^2 \right]}$ is the best constant such that,
	\be\label{3.27}
	\left| \int_{A_k}{\mathcal{M}\left( \vec{\xi},\vec{\tau} \right) \prod_{j=1}^k{f_j\left( \xi _j,\tau _j \right)}} \right|\le \lVert \mathcal{M} \rVert _{\left[ k;\mathbb{R}^2 \right]}\prod_{j=1}^k{\lVert f_j \rVert _{L^2\left( \mathbb{R}^2 \right)}}.
	\ee
	Recalling condition \eqref{3.23}, we have,
	\be\label{3.28}
	\left| \xi _1 \right|\sim\left| \xi _1+\xi _4 \right|=\left| \xi _2+\xi _3 \right|,\ |\xi_2|\sim|\xi_3|,\ \xi_2\xi_3<0.
	\ee
	Thus, for any $s>-\frac34$ and $\sigma\le\sigma_3=\frac54+s$, one has,
	\be\label{3.29}
	\frac{M}{\left< L_4 \right> ^{1-\sigma}}\les\frac{\left| \xi _1\xi _2\xi _3 \right|^{\sigma -s-1}}{\left< \xi _4 \right> ^{1-s}}\les\frac{\left| \xi _1\xi _2\xi _3 \right|^{\frac{1}{4}}}{\left< \xi _4 \right> ^{1-s}}\sim\frac{\left| \xi _2+\xi _3 \right|^{\frac{1}{4}}\left| \xi _2 \right|^{\frac{1}{2}}}{\left< \xi _4 \right> ^{1-s}}.
	\ee
	Hence, we have,
	\be
	\varGamma _{E\cap \left( d \right)}\lesssim \int_{A_4}{\left| \chi _{\varOmega}\frac{f_1\left( \xi _1,\tau _1 \right)}{\left< L_1 \right> ^b}\frac{\left| \xi _2+\xi _3 \right|^{\frac{1}{4}}\left| \xi _2 \right|^{\frac{1}{2}}f_2\left( \xi _2,\tau _2 \right) f_3\left( \xi _3,\tau _3 \right)}{\left< L_2 \right> ^b\left< L_3 \right> ^b}\frac{f_4\left( \xi _4,\tau _4 \right)}{\left< \xi _4 \right> ^{1-s}} \right|},
	\ee
	where $\chi _{\varOmega}$ is the characteristic function of the region $\varOmega$. Therefore, by \eqref{3.27}, it suffices to prove $\lVert \mathcal{M} \rVert _{\left[ 4;\mathbb{R}^2 \right]}\les1$, where $\mathcal{M}$ is defined by,
	\be\label{3.31}
	\mathcal{M}\left( \vec{\xi},\vec{\tau} \right) :=\frac{\chi _{\varOmega}\left| \xi _2+\xi _3 \right|^{\frac{1}{4}}\left| \xi _2 \right|^{\frac{1}{2}}}{\left< \xi _4 \right> ^{1-s}\prod_{j=1}^3{\left< L_3 \right> ^b}}.
	\ee
	Next, we make the following decomposition:
	\be\label{3.32}
	\mathcal{M}=\mathcal{M}_{(1,4)}\mathcal{M}_{(2,3)},\ \mathcal{M}_{(1,4)}:=\frac{1}{\left< L_1 \right> ^b\left< \xi _4 \right> ^{1-s}},\ \mathcal{M}_{(2,3)}:=\frac{\chi _{\varOmega}\left| \xi _2+\xi _3 \right|^{\frac{1}{4}}\left| \xi _2 \right|^{\frac{1}{2}}}{\left< L_2 \right> ^b\left< L_3 \right> ^b}.
	\ee 
	Then, by the composition property(see Lemma 3.7 in \cite{tao2006nonlinear}), it reduces to proving $\lVert \mathcal{M}_{(1,4)} \rVert _{\left[ 3;\mathbb{R}^2 \right]}\les1$ and $\lVert \mathcal{M}_{(2,3)} \rVert _{\left[ 3;\mathbb{R}^2 \right]}\les1$. For simplicity of notation, we will use,
	\be\label{3.33}
	 \xi^*:=\xi_2+\xi_3=-(\xi_1+\xi_4),\ \tau^*:=\tau_2+\tau_3=-(\tau_1+\tau_4),
	 \ee
	 \be\label{3.34}
	 \int_*{:=}\int_{\xi _1+\xi _4+\xi ^*=\tau _1+\tau _4+\tau ^*=0}{=\int_{\xi _2+\xi _3-\xi ^*=\tau _2+\tau _3-\tau ^*=0}}.
	 \ee
	(\textbf{Proof of} {\boldmath$\lVert \mathcal{M}_{(1,4)} \rVert _{\left[ 3;\mathbb{R}^2 \right]}\les1$}) By \eqref{3.27}, it suffices to prove,
	\be\label{3.35}
	\int_*{\frac{f_1\left( \xi _1,\tau _1 \right) f_4\left( \xi _4,\tau _4 \right) h\left( \xi ^*,\tau ^* \right)}{\left< L_1 \right> ^b\left< \xi _4 \right> ^{1-s}}}\les\lVert f_1 \rVert _{L_{\xi ,\tau}^{2}}\lVert f_4 \rVert _{L_{\xi ,\tau}^{2}}\lVert h \rVert _{L_{\xi ,\tau}^{2}},\ f_1,f_4,h\in L^2\left( \mathbb{R}^2 \right).
	\ee
	 Combining \eqref{3.33}, Plancherel’s equality, Hölder's inequality, and estimate \eqref{2.59}, we obtain,
	\be
	\begin{aligned}
		LHS\ of\ \eqref{3.35}=&\int_{\mathbb{R}^2}{h\left( \xi ^*,\tau ^* \right) \left( F_{b}^{\left( 1 \right)}J_{x}^{-\left( 1-s \right)}F_{0}^{\left( 4 \right)} \right) ^{\land}\left( -\xi ^*,-\tau ^* \right) d\xi ^*d\tau ^*},\\
		\sim&\int_{\mathbb{R}^2}{\check{h}F_{b}^{\left( 1 \right)}J_{x}^{-\left( 1-s \right)}F_{0}^{\left( 4 \right)}\left( x,t \right) dxdt}\\
		\les&\lVert \check{h} \rVert _{L_{x,t}^{2}}\lVert F_{b}^{\left( 1 \right)} \rVert _{L_{t}^{\infty}L_{x}^{2}}\lVert J_{x}^{-\left( 1-s \right)}F_{0}^{\left( 4 \right)} \rVert _{L_{t}^{2}L_{x}^{\infty}}\\
		\les&\lVert h \rVert _{L_{\xi ,\tau}^{2}}\lVert f_1 \rVert _{L_{\xi ,\tau}^{2}}\lVert J_{x}^{-\left( 1-s \right)}F_{0}^{\left( 4 \right)} \rVert _{L_{t}^{2}H_{x}^{ 1-s }}\les\lVert h \rVert _{L_{\xi ,\tau}^{2}}\lVert f_1 \rVert _{L_{\xi ,\tau}^{2}}\lVert f_4 \rVert _{L_{\xi ,\tau}^{2}}.
	\end{aligned}
    \ee
    where the Sobolev embedding was applied under the condition $1-s>\frac12$ and $\widehat{F_{\rho}^{\left( j \right)}}\left( \xi _j,\tau _j \right) :=\frac{f_j\left( \xi _j,\tau _j \right)}{\left< \left| \tau _j \right|-\phi \left( \xi _j \right) \right> ^{\rho}}$..\\
    (\textbf{Proof of} {\boldmath$\lVert \mathcal{M}_{(2,3)} \rVert _{\left[ 3;\mathbb{R}^2 \right]}\les1$}) By \eqref{3.27}, it suffices to prove,
    \be\label{3.37}
    \int_*{\frac{\chi _{\varOmega}\left| \xi ^* \right|^{\frac{1}{4}}\left| \xi _2 \right|^{\frac{1}{2}}f_{2}\left( \xi _2,\tau _2 \right) f_3\left( \xi _3,\tau _3 \right) h\left( -\xi ^*,-\tau ^* \right)}{\left< L_2 \right> ^b\left< L_3 \right> ^b}}\les\lVert f_2 \rVert _{L_{\xi ,\tau}^{2}}\lVert f_3 \rVert _{L_{\xi ,\tau}^{2}}\lVert h \rVert _{L_{\xi ,\tau}^{2}},\ f_2,f_3,h\in L^2\left( \mathbb{R}^2 \right).
    \ee
    By Cauchy-Schwarz inequality, one has,
    \be\label{3.38}
    LHS\ of \ \eqref{3.37}\les\left( \underset{\xi ^*,\tau ^*}{sup}\left| \xi ^* \right|^{\frac{1}{2}}\int_*{\frac{\chi _{\varOmega}\left| \xi _2 \right|}{\left< L_2 \right> ^{2b}\left< L_3 \right> ^{2b}}}d\xi _2d\tau _2 \right) ^{\frac{1}{2}}\lVert f_2 \rVert _{L_{\xi ,\tau}^{2}}\lVert f_3 \rVert _{L_{\xi ,\tau}^{2}}\lVert h \rVert _{L_{\xi ,\tau}^{2}}.
    \ee
    Thus, we only need to bound,
    \be
     \underset{\xi ^*,\tau ^*}{sup}\left| \xi ^* \right|^{\frac{1}{2}}\int_*{\frac{\chi _{\varOmega}\left| \xi _2 \right|}{\left< L_2 \right> ^{2b}\left< L_3 \right> ^{2b}}}d\xi _2d\tau _2.
    \ee
    For any $b>\frac12$, using the inequality $\int_{\mathbb{R}}{\frac{dx}{\left< x-\alpha \right> ^{2b}\left< x-\beta \right> ^{2b}}}\les\frac{1}{\left< \alpha -\beta \right> ^{2b}}$ (see Lemma 6.2 in \cite{erdogan2016regularity}), one has,
    \be\label{3.40}
    \int_*{\frac{d\tau _2}{\left< L_2 \right> ^{2b}\left< L_3 \right> ^{2b}}}\les\sum_{\delta _2,\delta _3=1,-1}{\left< \tau ^*-\delta _2\phi \left( \xi _2 \right) -\delta _3\phi \left( \xi _3 \right) \right> ^{-2b}},
    \ee
    where $\delta_2:=\operatorname{sgn}(\tau_2)$, $\delta_2:=\operatorname{sgn}(\tau_3)$. Let us denote $R(\xi_2,\xi^*,\tau^*,\delta_2,\delta_3):=\tau ^*-\delta _2\phi \left( \xi _2 \right) -\delta _3\phi \left( \xi _3 \right)$. Then, recalling from \eqref{3.28} that $\xi_2\xi_3<0$, we obtain by direct computation,
    \be\label{3.41}
    \frac{\partial R}{\partial \xi _2}=-\delta _2\operatorname{sgn} \left( \xi _2 \right) \left( 3\xi _2^2-\frac{1}{2} \right)+ \delta _3\operatorname{sgn} \left( \xi _3 \right) \left( 3\xi _3^2-\frac{1}{2} \right)=-\delta _2\operatorname{sgn} \left( \xi _2 \right) \left[ 3\xi _2^2-\frac{1}{2}+\delta _2\delta _3\left( 3\xi _3^2-\frac{1}{2} \right) \right] .
    \ee
    Hence, we have the following estimate,
    \be\label{3.42}
    \left| \frac{\partial R}{\partial \xi _2} \right|=\left\{ \begin{array}{ll}
    	3\left( \xi _2^2+\xi _3^2 \right) -1\sim\left| \xi _2 \right|^2\gtrsim\left| \xi ^* \right|\left| \xi _2 \right|,\ &if\ \delta _2\delta _3=1,\\
    	3\left| \xi _2+\xi _3 \right|\left| \xi _2-\xi _3 \right|\sim\left| \xi ^* \right|\left| \xi _2 \right|,\ &if\ \delta _2\delta _3=-1.\\
    \end{array} \right. 
    \ee
    Therefore, one has,
    \be\label{3.43}
    \begin{aligned}
    \underset{\xi ^*,\tau ^*}{sup}\left| \xi ^* \right|^{\frac{1}{2}}\int_*{\frac{\chi _{\varOmega}\left| \xi _2 \right|}{\left< L_2 \right> ^{2b}\left< L_3 \right> ^{2b}}}d\xi _2d\tau _2\les&\underset{\xi ^*,\tau ^*}{sup}\left| \xi ^* \right|^{\frac{1}{2}}\int_*{\sum_{\delta _2,\delta _3=1,-1}{\frac{\chi _{\varOmega}\left| \xi _2 \right|}{\left< R \right> ^{2b}}d\xi _2}}\\
    \les&\underset{\xi ^*,\tau ^*}{sup}\left| \xi ^* \right|^{\frac{1}{2}}\int_{\mathbb{R}}{\frac{\left| \xi _2 \right|dR}{\left< R \right> ^{2b}\left| \xi ^*\xi _2 \right|}}\les\underset{|\xi ^*|\gtrsim1}{sup}\left| \xi ^* \right|^{-\frac{1}{2}}\les1,
\end{aligned}
    \ee
    since $|\xi_*|\sim|\xi_1|\gtrsim1$. This completes the proof.
\end{proof}
\begin{rem}\label{rem 3.5}
	The estimate $\lVert \mathcal{M}_{(2,3)} \rVert _{\left[ 3;\mathbb{R}^2 \right]}\les1$ is actually a restricted bilinear $L^2$ Strichartz estimate under the frequency setting $|\xi_2|,|\xi_3|\gg1$, $|\xi_2|\sim|\xi_3|$. This type of estimate first appeared in \cite{grunrock2005bilinear}, where it was used to treat frequency interactions in complex settings, though only under assumption $|\xi_2|\ll|\xi_3|$. Under assumption $|\xi_2|,|\xi_3|\gg1$, $|\xi_2|\ll|\xi_3|$, we can derive a new estimate for SOBE as well, which may be useful in obtaining a sharp bilinear estimate(see Remark \ref{rem 1.7}).
\end{rem}
    \section{Counterexample to the trilinear estimate, proof of Theorem \ref{thm 1.4}}\label{section 4}
    \hspace{1em}
    This section is devoted to providing the following counterexample to the trilinear estimate. This counterexample in fact corresponds to \textbf{Case} D in our proof. Thus, there is reason to believe that the estimate we have derived on the region $A_4\setminus\varOmega$ is sharp.
    \begin{proof}(proof of Theorem \ref{thm 1.6}) Since \eqref{1.12} is equivalent to the $L^2$ estimate \eqref{3.4}, we will show a counterexample to \eqref{3.4}. First, let us set $N\gg1$, $\delta:=N^{-\frac12}$ and define the following regions.
    	\be\label{4.1}
    	A:=\left\{ \left( \xi ,\tau \right) \in \mathbb{R}^2|\left| \xi -N \right|\le \delta ,\left| \tau -\phi \left( \xi \right) \right|\le 1 \right\},\quad B:=\left\{ \left( \xi ,\tau \right) \in \mathbb{R}^2|\left| \xi +N \right|\le \delta ,\left| \tau +\phi \left( \xi \right) \right|\le 1 \right\},
    	\ee
    	where $\phi(\xi)=|\xi|^3-\frac{|\xi|}{2}$. Now we choose $f_1(\xi,\tau)=f_2(\xi,\tau):=\delta^{-\frac12}\chi_A(\xi,\tau)$, $f_3(\xi,\tau):=\delta^{-\frac12}\chi_B(\xi,\tau)$, where $\chi$ denotes the characteristic function. Next, we will proof that if $\left( \xi _1,\tau _1 \right), \left( \xi _2,\tau _2 \right)\in A$ and $\left( \xi _3,\tau _3 \right)\in B$, then, $\left( \xi _4,\tau _4 \right)=\left( -\xi _1-\xi _2-\xi _3,-\tau _1-\tau _2-\tau _3 \right)\in C$, where $C$ is defined as follows.
    	\be\label{4.2}
    	C:=\left\{ \left( \xi ,\tau \right) \in \mathbb{R}^2|\left| \xi +N \right|\les \delta ,\left| \tau +\phi \left( \xi \right) \right|\les 1 \right\}.
    	\ee
    	We denote,
    	\be\label{4.3}
    	\xi_1=N+a_1,\ \xi_2=N+a_2,\ \xi_3=-N+a_3,
    	\ee
    	\be\label{4.4}
    	\tau_1=\phi(\xi_1)+b_1,\ \tau_2=\phi(\xi_2)+b_2,\ \tau_3=-\phi(\xi_3)+b_3,
    	\ee
    	so that $|a_j|\le\delta$, $|b_j|\le1$ for $j=1,2,3$. Thus, one has,
    	\be\label{4.5}
    	|\xi_4+N|=|a_1+a_2+a_3|\le3\delta.
    	\ee
    	\be\label{4.6}
    	\tau_4+\phi(\xi_4)=-\phi(\xi_1)-\phi(\xi_2)+\phi(\xi_3)+\phi(\xi_4)-(b_1+b_2+b_3).
    	\ee
    	Since $|b_1+b_2+b_3|\le3$, we then estimate the resonance function $H:=-\phi(\xi_1)-\phi(\xi_2)+\phi(\xi_3)+\phi(\xi_4)$ in \eqref{4.6}. For simplicity, we use $a_4=-a_1-a_2-a_3$. Note that, 
    	\be\label{4.7}
    	\phi \left( N+x \right) =\phi \left( N \right) +\phi ^{\prime}\left( N \right) x+\frac12\phi ^{\prime\prime}\left( N \right) x^2+\frac16\phi ^{\prime\prime\prime}\left( N \right) x^3.
    	\ee
    	Hence, applying Taylor expansion \eqref{4.7} to $\phi$ near $N$ yields,
    	\be\label{4.8}\
    	\begin{aligned}
    	-H=&\phi \left( N+a_1 \right)+\phi \left( N+a_2 \right)-\phi \left( N-a_3 \right)-\phi \left( N-a_4 \right)\\
    	=&\phi ^{\prime}\left( N \right)(a_1+a_2+a_3+a_4)+3N(a_1^2+a_2^2-a_3^2-a_4^2)+o(1)\\
    	=&-6N(a_1+a_3)(a_2+a_3)+o(1).
    \end{aligned}
    	\ee
    	Therefore, we have,
    	\be\label{4.9}
    	|\tau_4+\phi(\xi_4)|\le|H|+3\les N\delta^2+1\les1.
    	\ee
    	Combining \eqref{4.5} and \eqref{4.9}, we obtain that $(\xi_4,\tau_4)\in C$. Now we choose $f_4(\xi,\tau)=\delta^{-\frac12}\chi_C(\xi,\tau)$. Then, we can conclude that,
    	\be\label{4.10}
    	\begin{aligned}
    	\left| \int_{A_4}{\frac{\left| \xi _4 \right|\left< \xi _1 \right> ^{-s}\left< \xi _2 \right> ^{-s}\left< \xi _3 \right> ^{-s}\prod_{j=1}^4{f_j\left( \xi _j,\tau _j \right)}}{\left< \xi _4 \right> ^{-s+2}\left< L_1 \right> ^b\left< L_2 \right> ^b\left< L_3 \right> ^b\left< L_4 \right> ^{1-\sigma}}} \right|\sim& N^{-2s-1}\delta^{-2}\int_{R^6}{\chi _A\left( \xi _1,\tau _1 \right)\chi _A\left( \xi _2,\tau _2 \right)\chi _B\left( \xi _3,\tau _3 \right)}\\
    	\sim& N^{-2s-1}\delta^{-2}\delta^{3}=N^{-2s-\frac32}.
    	\end{aligned}
    	\ee
    	Direct computation gives,
    	\be\label{4.11}
    	\|f_j\|_{L^2}\sim 1, \ j=1,2,3,4.
    	\ee
    	Therefore, if \eqref{3.4} holds, then, one has,
    	\be\label{4.12}
    	-2s-\frac32\le0,
    	\ee
    	which completes the proof.
    \end{proof}
    \section{Local well-posedness, proof of Theorem \ref{thm 1.2}}\label{section 5}
	\hspace{1em}
	In this section, we will use some existing conclusions on IVP of SOBE. First, we consider the linearized IVP as below.
	\be\label{5.1}
	\left\{ \begin{array}{l}
		u_{tt}-u_{xx}+ku_{xxxx}-u_{xxxxxx}=f_{xx}\left( x,t \right) ,\ x\in\mathbb{R},\quad t\in\mathbb{R},\\
		u\left( x,0 \right) =\ \varphi \left( x \right) ,\ u_t\left( x,0 \right) =\ \psi ^{\prime\prime}\left(x\right).\\
	\end{array} \right.
	\ee
	By Fourier transform and Duhamel’s principle, a solution of \eqref{5.1} can be given by,
	\be\label{5.2}
	u\left( x,t \right) =\left[ W_{\mathbb{R}}\left( \varphi ,\psi \right) \right]\left(x,t\right)+\int_0^t{\left[ W_{\mathbb{R}}\left( 0,f \right) \right] \left( x,t-\tau \right) d\tau},
	\ee
	with,
	\be\label{5.3}
	\left[ W_{\mathbb{R}}\left( \varphi ,\psi \right) \right] \left( x,t \right) :=\left[ V_1\varphi \right] \left( x,t \right) +\left[ V_2\psi \right] \left( x,t \right) ,
	\ee
	\be\label{5.4}
	\left[ V_1 \varphi \right] \left( x,t \right) :=\frac{1}{2}\int_{\mathbb{R}}{\left( e^{it\phi \left( \xi \right) +ix\xi}+e^{-it\phi \left( \xi \right) +ix\xi} \right) \hat{\varphi}\left( \xi \right) d\xi},
	\ee
	\be\label{5.5}
	\left[ V_2 \psi  \right] \left( x,t \right) :=\frac{1}{2i}\int_{\mathbb{R}}{\left( e^{it\phi \left( \xi \right) +ix\xi}-e^{-it\phi \left( \xi \right) +ix\xi} \right) \frac{\xi ^2\hat{\psi}\left( \xi \right)}{\phi \left( \xi \right)}d\xi}.
	\ee
	In the rest of the paper, we let $\eta \left( t \right) \in C_{0}^{\infty}\left( \mathbb{R} \right)$ be a cut-off function satisfying,
	$$\eta \left( t \right) \equiv 1,\ t\in \left( -1,1 \right) ,\ supp\ \eta \subset \left( -2,2 \right) .$$ 
	The following estimates are essential to establish the local well-posedness and can be found in \cite{esfahani2012local,esfahani2014bilinear}.
\begin{lem}\label{lem 5.1}
	For $s,b\in \mathbb{R}$, one has,
	$$\lVert \eta \left( t \right) \left[ W_{\mathbb{R}}\left( \varphi ,\psi \right) \right]\left(x,t\right) \rVert _{X^{s,b}}\lesssim\lVert \varphi \rVert _{H^s\left( \mathbb{R} \right)}+\lVert \psi \rVert _{H^{s-1}\left( \mathbb{R} \right)}.$$
\end{lem} 
\begin{lem}\label{lem 5.2}
	For $s\in \mathbb{R}$, $-\frac{1}{2}<b^{\prime}\le 0\le b\le b^{\prime}+1$ and $0<T<1$, we have,
	$$\Big\lVert \eta \left( \frac{t}{T} \right) \int_0^t{\left[ W_{\mathbb{R}}\left( 0,f \right) \right] \left( x,t-\tau \right) d\tau} \Big\rVert _{X^{s,b}}\le T^{1+b^{\prime}-b}\Big\lVert \left( \frac{\hat{f}\left( \xi ,\tau \right)}{\phi \left( \xi \right)} \right) ^{\lor} \Big\rVert _{X^{s,b^{\prime}}}.$$
\end{lem}
By Lemma \ref{lem 5.1}, Lemma \ref{lem 5.2}, Theorem \ref{thm 1.6} and contraction mapping principle, we can obtain Theorem \ref{thm 1.2}.
\begin{proof}(proof of Theorem \ref{thm 1.2}) We denote $\|(\varphi,\psi)\|_{\mathbb{H}^s}:=\|\varphi\|_{H^s}+\|\psi\|_{H^{s-1}}$ and define the following Picard iteration map $\varLambda$ associated with the integral equation \eqref{5.2} in localized time $T$,
	\be\label{5.6}
	\varLambda u=\eta \left( t \right) \left[ W_{\mathbb{R}}\left( \varphi ,\psi \right) \right] \left( x,t \right) +\eta _T\int_0^t{\left[ W_{\mathbb{R}}\left( 0,\eta _Tf \right) \right] \left( x,t-\tau \right) d\tau}.
	\ee
	It can be checked that if $u$ solves \eqref{5.6}, then it is a solution of \eqref{5.1} in time interval $[0,T]$. First, we consider the space $X^{s,b}(d):=\left\{ u|\lVert u \rVert _{X^{s,b}}\le d \right\}$, $d$ is to be determined. For $f=u^3$, $u,v\in X^{s,b}(d)$, by Lemma \eqref{lem 5.1}, \eqref{lem 5.2}, Theorem \ref{thm 1.6} with $b^{\prime}:=\sigma-1$, $\delta:=\sigma-b$, one has,
	\be\label{5.7}
	\|\varLambda u\|_{X^{s,b}}\les\|(\varphi,\psi)\|_{\mathbb{H}^s}+\|u\|^3_{X^{s,b}}\le c(\|(\varphi,\psi)\|_{\mathbb{H}^s}+T^{\delta}\|u\|^3_{X^{s,b}}),
	\ee
	\be\label{5.8}
	\|\varLambda (u-v)\|_{X^{s,b}}\le cT^{\delta}\|u-v\|_{X^{s,b}}(\|u\|^2_{X^{s,b}}+\|v\|^2_{X^{s,b}}+\|u\|_{X^{s,b}}\|v\|_{X^{s,b}})\le3cd^2T^{\delta}\|u-v\|_{X^{s,b}}.
	\ee
	Now we choose $d:=2c\|(\varphi,\psi)\|_{\mathbb{H}^s}$ and $T:=\min \left\{ \left( 6cd^2 \right) ^{-\frac{1}{\delta}},1 \right\}$ so that,
	\be\label{5.9}
	\|\varLambda u\|_{X^{s,b}}\le d,
	\quad \|\varLambda (u-v)\|_{X^{s,b}}\le \frac12\|\varLambda u-v\|_{X^{s,b}}.
	\ee
	Thus, contraction mapping principle yields the desired result.
\end{proof}

\end{document}